\documentclass[12pt,a4paper]{amsart}

\usepackage[english]{babel}
\usepackage[T1]{fontenc}
\usepackage[utf8]{inputenc}

\usepackage{amsmath, amsthm, amscd, amsfonts}
\usepackage{amssymb, tikz}
\usepackage{mathtools}

\usepackage{hyperref}
\usepackage[capitalise]{cleveref}

\usepackage{setspace}
\newtheorem{theorem}{Theorem}[section]
\theoremstyle{plain}
\newtheorem{lem}[theorem]{Lemma}

\theoremstyle{definition}
\newtheorem{rem}{Remark}
\newtheorem{dfn}{Definition}
\newtheorem{lemma}[theorem]{Lemma}
\newtheorem{nota}{Notation}
\newtheorem{con}{Convention}

\newtheorem*{diam}{$\diamondsuit_{\aleph_{1}}$ Axiom}
\newtheorem*{mart}{Martin's Axiom ($\mathrm{MA}_{\kappa}$)}

\newcommand{\M}{\mathcal{M}}
\newcommand{\N}{\mathcal{N}}
\newcommand{\K}{\mathcal{K}}
\newcommand{\LL}{\mathcal{L}}
\newcommand{\PP}{\mathcal{P}}
\newcommand{\zf}{\mathrm{ZF}}

\newcommand{\D}{\mathrm{Diag_{el}}}
\newcommand{\e}{\mathrm{Ext_{\M}}}
\newcommand{\en}{\mathrm{Ext_{\N}}}
\newcommand{\rk}{\mathrm{rk}}

\title{$\omega$-Standard models of $\zf$ and proper end extensions}

\author[Saeideh Bahrami]{Saeideh Bahrami$^{ \MakeLowercase a}$}
\address[a]{School of Mathematics\\
 Institute for Research in Fundamental Sciences (IPM)\\
  P.O. Box:
19395-5746\\
Tehran-Iran.}
 \email{bahrami.saeideh@gmail.com}

\author[Mohammad Golshani]{Mohammad Golshani$^{ \MakeLowercase b}$}
\address[b]{School of Mathematics\\
 Institute for Research in Fundamental Sciences (IPM)\\
  P.O. Box:
19395-5746\\
 Tehran-Iran.}
\email{golshani.m@gmail.com}
\urladdr{http://math.ipm.ac.ir/~golshani/}

\author[Saharon Shelah]{Saharon Shelah$^{ \MakeLowercase c}$}
\address[c]{Einstein Institute of Mathematics\\
Edmond J. Safra Campus, Givat Ram\\
The Hebrew University of Jerusalem\\
Jerusalem, 91904, Israel\\
 and \\
 Department of Mathematics\\
 Hill Center - Busch Campus \\
 Rutgers, The State University of New Jersey \\
 110 Frelinghuysen Road \\
 Piscataway, NJ 08854-8019 USA}
\email{shelah@math.huji.ac.il}
\urladdr{http://shelah.logic.at}

\thanks{The second author's research has been supported by a grant from IPM (No. 1405030417).  The third author's research partially supported by the Israel Science Foundation (ISF) grant no: 1838/19, and Israel Science Foundation (ISF) grant no: 2320/23; Research partially
supported by the grant Independent Theories NSF-BSF, (BSF 3013005232). The third author is grateful to Craig Falls for providing typing services that were used during the work on the paper. This is F2429 in Shelah's list of publications.}



\begin{document}
\begin{abstract}
Recently, Enayat showed that there exists a model of $\zf$ which has no proper end extensions and asked if there is such a model which is $\omega$-standard. We show that, relative to the existence of a countable $\omega$-standard model of $\zf+\mathrm{AC}_{\aleph_0}$, the answer to Enayat's question for models of $\zf+\mathrm{AC}_{\aleph_0}$ of size $\aleph_1$ is independent of $\mathrm{ZFC}$.
\end{abstract}
\maketitle

\section{Introduction}
In \cite[Theorem~5.18]{en}, A. Enayat has shown that \textit{every countable model of $\zf $ has an elementary extension of cardinality $\aleph_1$ that has no proper end extension to a model of $\zf$}. Enayat's proof relies on \textit{weakly Rubin} models, a weakening of the Rubin models of \cite{r}. By their very definition, such models cannot be $\omega$-standard. Consequently, Enayat asked in \cite[Question~5.21]{en} whether there exists an $\omega$-standard model of $\zf$ with no proper end extension to a model of $\zf$. We show that under Martin's axiom and the failure of the continuum hypothesis, every $\omega$-standard model of $\zf$ of size
$\aleph_1$ has a proper end extension, see Theorem \ref{ex}. On the other hand, assuming the diamond principle, every countable $\omega$-standard model of $\zf+\mathrm{AC}_{\aleph_0}$ has an $\omega$-standard elementary extension of size $\aleph_1$ which has no proper end extension, see Theorem \ref{main}. Both alternatives can be forced over a universe containing the given countable model, which remains $\omega$-standard in either forcing extension.

\section{Preliminaries}
Throughout this paper, for any language $\LL$,  we use symbols such as $\M$, $\N$,  $\M_{0}$, and etc. for $\LL$-structures  and denote their universes by  $M$, $N$, $M_{0}$, and etc. respectively. For every $\LL$-structure $\M$, we write $\LL(\M)$ for the expansion of $\LL$ by adding $\lVert M\rVert$-many constant symbols, one for each element of $M$ (where $\lVert M\rVert$ is the cardinality of $M$). Moreover, if $\M^{+}$ is the expansion of $\M$ to $\LL(\M)$, then $\D(\M)$ is $\mathrm{Th}(\M^{+})$.

An $\LL$-type $p(\bar{x})$ over a consistent set $\Gamma$ of $\LL$-sentences is called \textit{isolated} if there exists some $\LL$-formula $\varphi(\bar{x})$ such that $\Gamma+\exists\bar{x}\,\varphi(\bar{x})$ is consistent and $\Gamma\vdash\forall\bar{x}\ (\varphi(\bar{x})\rightarrow\psi(\bar{x}))$, for all $\psi(\bar{x})\in p(\bar{x})$. Otherwise, $p(\bar{x})$ is called \textit{non-isolated}. We recall the following well-known model theoretic theorem (e.g. see \cite{m}):

\begin{lem}[Omitting Types Theorem] \label{om}
	Suppose $\LL$ is a countable language, $\Gamma$ is a consistent set of $\LL$-sentences, and $X$ be a countable family of non-isolated types over $\Gamma$. Then there exists a countable model of $\Gamma$ which omits all the types in $X$.
\end{lem}

 Moreover, we fix the following $\LL_{\mathrm{set}}$-formulas:
\begin{itemize}
\item $|x|=y $ stands for "\textit{The cardinality of $x$ is equal to $y$}",
\item $x\in$$^{\omega}y$ stands for "\textit{$x$ is an $\omega$-sequence of elements of $y$}".
\item $x\trianglelefteq y$ stands for "\textit{$x$ and $y$ are sequences and $x$ is an initial segment of $y$}".
\item $\mathrm{lg}(\bar{z})$ stands for "\textit{the length of $\bar{z}$}".
\item $x\in^{\mathrm{lg}(\bar{z})}y$ stands for "\textit{$x$ is a sequence of element of $y$ whose length is equal to the length of $\bar{z}$}".
\item $\mathrm{Cov(meagre)}=y$ stands for "\textit{$y$ is the minimal cardinal  number which is the cardinality  of a family $\mathcal{F}$ of meagre subsets of $[0,1]$ such that $\bigcup_{A\in\mathcal{F}}A=[0,1]$}".
\item $\mathrm{Hartog}(x)=y$ stands for "\textit{$y$ is the least ordinal number $\alpha$ such that there is no injective function from  $\alpha$ into $x$.}".
\end{itemize}

\begin{dfn}
	Suppose $\M$ and $\N$ are two $\LL$-structures (where $\LL_{\mathrm{set}}\subseteq\LL$) such that $\M$ is a submodel of $\N$.
	\begin{itemize}
		\item $\M$ is said to be \textit{$\omega$-standard} if $(\omega^{\M},\in^{\M})\cong(\omega,\in)$.
		\item For $a\in M$, we define $\e(a):=\{m\in M: \ m\in^{\M}a\}$.
		\item $\N$ is said to be an \textit{end extension} of $\M$, denoted by $\M\subseteq_{e}\N$, if $\M\subseteq\N$, and for every $a\in M$ it holds that $\e(a)=\en(a) $. If $\N$ is also an elementary extension of $\M$, we write $\M\preceq_{e}\N$.
		\item By $\M\subseteq_{\mathrm{int}}\N$ we mean that $\M\subseteq \N$ and $\mathrm{Ord}^{\M}$ is an initial segment of $\mathrm{Ord}^{\N}$. Moreover, $\M\subseteq_{ee}\N$ denotes  that $\M\subseteq_{e}\N$ and $\mathrm{Ord}^{\M}=\mathrm{Ord}^{\N}$. If $\N$ is also an elementary extension of $\M$, we write $\M\preceq_{\mathrm{int}}\N$ or $\M\preceq_{ee}\N$, respectively.
		\item Suppose $\M$ and $\N$ are models in which the rank function is defined. $\N$ is said to be a \textit{rank extension} of $\M$, denoted by $\M\subseteq_{\rk}\N$, if $\M\subseteq\N$, and for every $a\in M$ and for all $b\in N\setminus M$ it holds that $\N\models \rk(a)<\rk(b)$ (where $\rk(.)$ denotes the rank function).
		\item By $\M\subset_{e}\N$ (or $\M\prec_{e}\N$) and $\M\subset_{\rk}\N$ (or $\M\prec_{\rk}\N$) we mean $\N$ is a proper (elementary) end and rank  extension of $\M$, respectively.
		\item $\N$ is said to be a \textit{conservative extension} of $\M$ if for every definable subset $D$ of  $\N$, $M\cap D$ is definable in  $\M$.
	\end{itemize}
\end{dfn}
The following lemma is well-known in the literature of models of set theory:
\begin{lem}
	\label{elrk}
Suppose $\M$ and $\N$ are two $\LL_{\mathrm{set}}$-structures in which $\omega$ and the rank function are defined, and $V_{\rk(a)+1}$ is well-defined for every element $a$ of the model.
\begin{itemize}
\item[(1)] If $\M\subseteq_{\rk}\N$, then $\M\subseteq_{e}\N$.
\item[(2)]  $\M\preceq_{e}\N$ if and only if $\M\preceq_{\rk}\N$.
\item[(3)] If $\M\preceq_{e}\N$ and $\M$ is $\omega$-standard, then $\N$ is also $\omega$-standard.
\end{itemize}
\end{lem}

\begin{proof}
For (3), elementarity gives $\omega^{\M}=\omega^{\N}$, and end extension preserves its members. To prove (1), suppose $a\in M$ and $b\in N$ such that $b\in\en(a)\setminus\e(a)$. Then $b\notin M$, so $\N\models\rk(a)<\rk(b)$, contradicting $\N\models b\in a$.

In order to show (2), suppose $\M\preceq_{e}\N$ but $\M\npreceq_{\rk}\N$. So there exist some $a\in M$ and some $b\in N\setminus M$ such that $\N\models\rk(b)\leq\rk(a)$. Let $c:=\textbf{V}_{\rk(a)+1}^{\M}$, and consider the following sentence $\sigma$:
$$ \exists x \ (\rk(x)\leq\rk(a) \ \wedge \ x\notin c).$$
Since, $\M\subseteq_{e}\N$ it holds that  $\N\models \sigma$. But $\M\models\neg \sigma$ which is a contradiction to $\M\preceq\N$.
The other direction is trivial.
\end{proof}

\begin{lem}[{Enayat \cite[Theorem~5.1]{en}}]
	\label{en}
	No model of $\zf$ has a proper conservative end extension satisfying $\zf$.
\end{lem}

\begin{nota}
We use the usual set-theoretic metatheory. Throughout this paper, $\LL_{\mathrm{set}}$ is the language of set theory, and all models of $\zf$ are in this language. By definability we mean definability with parameters. In the definition of $\M\preceq_{\textbf{a}}^{\rk}\N$ below, $|b|\leq|a|$ means that there is an injection from $b$ into $a$, and $|a|>\aleph_0$ means $|a|\nleq\aleph_0$. We state explicitly when $\mathrm{AC}_{\aleph_0}$, the axiom of countable choice, is needed.
\end{nota}

Below, we recall the statements of two axioms which are independent  of $\zf$ and  will be used in this paper:

\begin{diam}[Jensen \cite{jensen}]
There exists a sequence $\langle S_{\alpha}: \ \alpha<\omega_{1}\rangle$ such that $S_{\alpha}\subseteq\alpha$ and for every $S\subseteq\omega_{1}$ the set $\{\alpha<\omega_{1}: \ S\cap\alpha=S_{\alpha}\}$ is a stationary subset of $\omega_{1}$.
\end{diam}
\begin{mart}[Solovay-Tennenbaum \cite{solovay}]
	If $(\mathrm{P},<)$ is a partially ordered
	set that satisfies the countable chain condition (c.c.c.), then $\text{MA}_{\kappa}(\mathrm{P})$ is the statement that  if  $\mathcal{D}$ is a collection  of  at most $\kappa$  dense subsets of $\mathrm{P}$, then there exists a $\mathcal{D}$-generic filter on $\mathrm{P}$. By $\text{MA}_{\kappa}$
we mean $\text{MA}_{\kappa}(\mathrm{P})$ holds for all c.c.c. partially ordered
	sets $\mathrm{P}$.
\end{mart}

\section{Existence of end extensions}

We first show that under mild cardinal arithmetic assumptions, $\omega$-standard models of $\zf$ may have a proper end extension to a model of $\zf$.
 Here $\mathrm{Cov(meagre)}$ is computed in the universe. We use the well-known fact that if $\mathrm{Cov(meagre)}=\theta$, then $\text{MA}_{\kappa}(\mathrm{P})$ holds for all $\kappa<\theta$ and all countable partially ordered sets $\mathrm{P}$ (see \cite[Theorem 7.13]{blass}).

\begin{theorem}\label{ex}
Suppose  $\M$ is an $\omega$-standard model of $\zf$ whose cardinality is less than $\mathrm{Cov(meagre)}$ or just the cardinality of $\e((\PP(\omega))^{\M})$ is less than $\mathrm{Cov(meagre)}$. Then there exists some proper end extension $\N$ of $\M$ to a model of $\zf$.
\end{theorem}
\begin{proof}
Let $\mathrm{P}=\mathrm{Add}(\omega,1)$ be the Cohen forcing for adding a new subset of $\omega$. Since $\M$ is $\omega$-standard, $\mathrm{P}^{\M}$ is the actual countable Cohen forcing, and every dense subset of it in $\M$ is coded by a member of $\e((\PP(\omega))^{\M})$. Thus by the above fact there exists a filter $\textbf{G}$ which is $\mathrm{P}$-generic over $\M$. Put $\N:=\M[\textbf{G}]$, using the usual interpretation of forcing names modulo $\textbf{G}$ if $\M$ is not well-founded. The forcing theorem for set forcing in $\zf$ gives $\N\models\zf$ and $\M\subseteq_e\N$. Indeed, if a condition forces a name to belong to an old set, every stronger condition has an extension deciding which member of that set it names. The Cohen real is not in $M$, so the extension is proper.
\end{proof}

\section{$\omega$-Standard models with no proper end extensions}
\begin{con}
In this section, we work with models of $\zf$.
\end{con}

\begin{dfn}
Assume $\M\preceq\N\models\zf$ and $\textbf{a}\in M$ such that $\M\models "\textbf{a} \text{ is not finite}"$.
\begin{itemize}
\item By $\M\preceq_{\textbf{a}}^{\rk}\N$ we mean that for every $a\in M$ with $\M\models |a|\leq |\textbf{a}|$, we have $\e(a)=\en(a)$.
\item  By $\M\prec_{\textbf{a}}^{\rk}\N$ we mean that $\M\preceq_{\textbf{a}}^{\rk}\N$ and $\M\neq\N$.
\item For every $b\in M$, working in $\M$, by induction on $\alpha\in\mathrm{Ord}^{\M}$ we define $"\alpha\leq\rk_{\textbf{a}}^{\M}(b)"$ as follows:
\begin{itemize}
\item Always $0\leq\rk_{\textbf{a}}^{\M}(b)$,
\item $1\leq\rk_{\textbf{a}}^{\M}(b)$ iff $\M\models 2\leq|b|$,
\item If $2\leq\alpha$, then $"\alpha\leq\rk_{\textbf{a}}^{\M}(b)"$ is equivalent to:
$$\M\models \forall \beta<\alpha \ \forall f:b\rightarrow \PP(\textbf{a})\setminus\{\emptyset\} \ \exists x\in\textbf{a} \ \beta\leq\rk_{\textbf{a}}^{\M}(\{y\in b: \ x\in f(y)\}). $$
\end{itemize}
This defines $\rk_{\textbf{a}}^{\M}(b)\in \mathrm{Ord}^{\M}\cup\{\infty\}$. Here the recursion is carried out in $\M$ on the subsets of $b$, so the relations $\alpha\leq\rk_{\textbf{a}}^{\M}(b)$ and $\rk_{\textbf{a}}^{\M}(b)=\infty$ are first-order definable. By induction, if $c\subseteq b$, then $\rk_{\textbf{a}}^{\M}(c)\leq\rk_{\textbf{a}}^{\M}(b)$.
\item Let $\rk^{\M}(\textbf{a}):=\{b\in M: \ \rk_{\textbf{a}}^{\M}(b)<\infty\}$.
\end{itemize}
\end{dfn}

\begin{lem}\label{rklem}
Let $\M\models\zf$, $\textbf{a},b\in M$, and $\M\models$ ``$\textbf{a}$ is not finite".
Then:
\begin{itemize}
\item[(1)] If $\M\models|b|\leq|\textbf{a}|$, then $\rk_{\textbf{a}}^{\M}(b)<\infty$.
\item[(2)] If  $\rk_{\textbf{a}}(b)<\infty$, then $ \rk_{\textbf{a}}(b)<\mathrm{Hartog}(X(b))$, where $X(b)$ is defined by recursion as follows:
\begin{center}
\begin{itemize}
	\item $\Upsilon_0(b)= \{\langle\rangle\},$
	
	\item $b_{\langle\rangle} = b, $
	
	\item $ \Upsilon_{n+1}(b) = \left\{\eta^\frown \langle(f,x)\rangle :
	\eta \in \Upsilon_n(b),\ f:b_\eta \to \mathcal P(\textbf{a})\setminus\{\varnothing\},\ x \in \textbf{a}\right\},$
	
	\item $b_{\eta^\frown\langle(f,x)\rangle}=  \{y \in b_\eta : x \in f(y)\}.
	$
\end{itemize}
Let
\[
\Upsilon(b)=\bigcup_{n<\omega}\Upsilon_n(b) ~~~\& ~~~X(b):=\mathcal P(\Upsilon(b)).
\]
\end{center}
\item[(3)] If $\M\models\zf+\mathrm{AC}_{\aleph_{0}}$ and $\M\models |b| \nleq \aleph_{0}$, then $\rk_{\omega}(b)=\infty$.
\end{itemize}
 \end{lem}
\begin{proof}
We work in $\M$.
\begin{itemize}
\item[(1)] Fix an injection $g:b\longrightarrow\textbf{a} $. Then, we define $f:b\longrightarrow\PP(\textbf{a})\setminus\{\emptyset\}$ such that $f(a)=\{g(a)\}$ for every $a\in b$. So, for every $x\in \textbf{a}$ we have:
\begin{equation*}
	A_{f,x}:=\{a\in b: \ x\in f(a)\}=\{a\in b: \ x=g(a)\}=
	\begin{cases}
		\{a\} & \text{if $\exists a\in b \ g(a)=x$}\\
		\emptyset & \text{o.w.}
	\end{cases}
\end{equation*}
As a result, $\rk_{\textbf{a}}^{\M}(A_{f,x})=0$ for all $x\in \textbf{a}$, which implies that $\rk_{\textbf{a}}^{\M}(b)\leq 1$.

\item[(2)]  Assume $\rk_{\textbf{a}}(b)<\infty$. We make the following claims:

\textit{Claim 1.}
Let $\eta\in\Upsilon(b)$ and $\alpha$,$\gamma\in\mathrm{Ord}^{\M}$ such that $\alpha<\gamma= \operatorname{rk}_{\textbf{a}}^{\M}(b_\eta)$.
Then there exist a function
$
f:b_\eta\to \mathcal P({\textbf{a}})\setminus\{\varnothing\}
$
and an element $x\in {\textbf{a}}$ such that
\[
\alpha\le \operatorname{rk}_{\textbf{a}}^{\M}(b_\nu) < \gamma,
\]
where $\nu=\eta^\frown\langle(f,x)\rangle.$

\textit{Proof of Claim 1.}  Suppose by the way of contradiction that for every function
\[
f: b_\eta \to \mathcal P({\textbf{a}})\setminus\{\varnothing\}
\]
and every $x\in {\textbf{a}}$, if
$\alpha\le \operatorname{rk}_{\textbf{a}}^{\M}(\{y\in b_\eta: x\in f(y)\}),$
then
${\gamma\le \operatorname{rk}_{\textbf{a}}^{\M}(\{y\in b_\eta: x\in f(y)\})}$.
We show that this implies
\[
\gamma+1\le \operatorname{rk}_{\textbf{a}}^{\M}(b_\eta),
\]
contradicting $\gamma=\operatorname{rk}_{\textbf{a}}^{\M}(b_\eta)$.

To verify $\gamma+1\le \operatorname{rk}_{\textbf{a}}^{\M}(b_\eta)$, let $\beta<\gamma+1$ and let
$
f:b_\eta\to \mathcal P({\textbf{a}})\setminus\{\varnothing\}
$
be arbitrary. We must find $x\in {\textbf{a}}$ such that
\[
\beta\le \operatorname{rk}_{\textbf{a}}^{\M}(\{y\in b_\eta: x\in f(y)\}).
\]
Because  $\alpha<\gamma$,  we obtain some $x\in {\textbf{a}}$ such that
$\alpha\le \operatorname{rk}_{\textbf{a}}^{\M}(\{y\in b_\eta:x\in f(y)\}).$
For $\gamma=1$ this follows from $\alpha=0$ and $\textbf{a}\neq\emptyset$. For $\gamma\geq 2$ it follows from the definition of the rank. By the contradiction hypothesis, this implies
$$\beta \leq \gamma\le \operatorname{rk}_{\textbf{a}}^{\M}(\{y\in b_\eta: x\in f(y)\}).$$
Thus,  $\gamma+1\le \operatorname{rk}_{\textbf{a}}^{\M}(b_\eta),$ a contradiction.

\hfill \textit{\qed End of the proof of Claim 1}\\

\textit{Claim 2.}
Let $\eta\in\Upsilon(b)$ and $\gamma\in\mathrm{Ord}^{\M}$ such that $\gamma\leq \operatorname{rk}_{\textbf{a}}^{\M}(b_\eta)$.
Then there exists $\eta \unlhd \nu \in \Upsilon(b)$ such that $\operatorname{rk}_{\textbf{a}}^{\M}(b_\nu)=\gamma.$

\textit{Proof of Claim 2.} Let
\[
\Sigma=\{\operatorname{rk}_{\textbf{a}}^{\M}(b_\nu): \eta \unlhd \nu \in \Upsilon(b) \text{ and }  \operatorname{rk}_{\textbf{a}}^{\M}(b_\nu) \geq \gamma  \}.
\]
As $\gamma\leq \operatorname{rk}_{\textbf{a}}^{\M}(b_\eta)$ and since every subset of $b$ has ordinal rank when $\rk_{\textbf{a}}^{\M}(b)<\infty$, the set $\Sigma$ is non-empty. Let $\beta=\min(\Sigma)$ and let $\eta \unlhd \nu \in \Upsilon(b)$ be a witness, namely $\operatorname{rk}_{\textbf{a}}^{\M}(b_\nu)=\beta$.
Suppose by the way of contradiction that $\gamma < \beta.$ By Claim 1,
there are $f:b_\nu\to \mathcal P({\textbf{a}})\setminus\{\varnothing\}$
and  $x\in {\textbf{a}}$ such that
\[
\gamma \le \operatorname{rk}_{\textbf{a}}^{\M}(b_\mu) < \beta,
\]
where $\mu=\nu^\frown\langle(f,x)\rangle.$ This contradicts the choice of $\beta=\min(\Sigma).$

\hfill \textit{\qed End of the proof of Claim 2}\\

Finally, for each ordinal $\alpha$, define
\[
A_\alpha:=\{\eta\in\Upsilon(b): \alpha\le \rk_{\textbf{a}}^{\M}(b_\eta)\}.
\]
Then $A_\alpha\subseteq\Upsilon(b)$, so $A_\alpha\in X(b)$.

\textit{Claim 3.}  If $\alpha$,$\gamma\in\mathrm{Ord}^{\M}$ such that $\alpha<\gamma \le \operatorname{rk}_{\textbf{a}}^{\M}(b)$, then
$A_\gamma \subsetneqq A_\alpha.$

\textit{Proof of Claim 3.}
 If $\eta\in A_\gamma$, then
$\gamma\le \operatorname{rk}_{\textbf{a}}^{\M}(b_\eta),$
hence also
$
\alpha\le \operatorname{rk}_{\textbf{a}}^{\M}(b_\eta),
$
so $\eta\in A_\alpha$. Thus $A_\gamma \subseteq A_\alpha.$

On the other hand,
since
$
\gamma\le \operatorname{rk}_{\textbf{a}}^{\M}(b)=\operatorname{rk}_{\textbf{a}}^{\M}(b_{\langle\rangle}),
$
Claim 2 implies that for some $\eta \in \Upsilon(b), \operatorname{rk}_{\textbf{a}}^{\M}(b_\eta)=\gamma$,
hence Claim 1,
 applied to $\eta$ yields some
$\eta \unlhd \nu\in\Upsilon(b)$ such that
\[
\alpha\le \operatorname{rk}_{\textbf{a}}^{\M}(b_\nu) < \gamma.
\]
This implies that $\nu\in A_\alpha\setminus A_\gamma,$ and hence $A_\gamma \neq A_\alpha.$
\hfill \textit{\qed End of the proof of Claim 3}\\

As a result, by Claim  3 the map $\alpha\longmapsto A_\alpha$
is an injective map from  $\rk_{\textbf{a}}^{\M}(b)$ into
$X(b)=\mathcal P(\Upsilon(b))$. So $\rk_{\textbf{a}}^{\M}(b)<\mathrm{Hartog}(X(b)) $.
\item[(3)] By induction on $\alpha\in\mathrm{Ord}^{\M}$ we show that:
$$ (\ast_{\alpha}): \ \ \ \forall a \ (|a| \nleq \aleph_{0}\rightarrow\alpha\leq\rk_{\omega}^{\M}(a)).$$ The cases $\alpha=0,1$ are clear from the definition of $\rk_{\omega}^{\M}$. Suppose $\alpha\in\mathrm{Ord}^{\M}$ is given such that  $(\ast_{\gamma})$ holds for all $\gamma<\alpha$. If $\alpha$ is a limit ordinal, $(\ast_{\alpha})$ clearly holds. So suppose $\alpha=\gamma+1$ and let $a\in M$ such that $|a| \nleq\aleph_{0}$. Moreover, let $f:a\longrightarrow\PP(\omega)\setminus\{\emptyset\}$. So, $a=\bigcup_{n<\omega}\{y\in a: \ n\in f(y)\}$. Since $\M\models\mathrm{AC}_{\aleph_{0}}$ and $|a| \nleq\aleph_{0}$, we can infer that there exists some $n<\omega$ such that $|\{y\in a: \ n\in f(y)\}| \nleq \aleph_{0}$. As a result, by using induction hypothesis, we have $\gamma\leq\rk_{\omega}^{\M}(\{y\in a: \ n\in f(y)\})$, and this finishes the proof.
\end{itemize}
\end{proof}

\begin{rem}
	\begin{itemize}
\item[(1)]	If $\kappa$ is an infinite cardinal in $\M$ such that $\M\models\zf+\mathrm{AC}_{\kappa}$ and $b\in M$ such that $\M\models |b|\nleq\kappa$, then a similar argument to the proof of part (3)  of the above argument implies that $\rk_{\textbf{a}}^{\M}(b)=\infty$ for every $\textbf{a}\in M$ such that $\M\models\textbf{a}\text{ is infinite and }|\textbf{a}|\leq\kappa$.
\item[(2)] In Gitik's model of $\zf$ (see \cite[Theorem 6.3]{gitik}), $\rk_\omega(b)<\infty$ for every $b$. In fact, in that model every set can be obtained from the at most countable sets by iterating countable unions. We use induction along this iteration. If $|b|\leq\aleph_0$, use Lemma \ref{rklem}(1). If $b=\bigcup_{n<\omega}b_n$ and $\rk_\omega(b_n)<\infty$ for all $n<\omega$, we may assume the $b_n$'s are disjoint, by monotonicity of the rank. Let $\alpha$ be an ordinal greater than all $\rk_\omega(b_n)$ and define $f:b\longrightarrow\PP(\omega)\setminus\{\emptyset\}$ by $f(y)=\{n\}$ if $y\in b_n$. Then $\rk_\omega(b)<\alpha+1$, by the definition of the rank.
\end{itemize}
\end{rem}

\begin{nota}
Assume $\M\models\zf$ and $p:=\varphi(x,\bar{y},\bar{z})=\varphi_{p}(x,\overline{y_{p}},\overline{z_{p}}),\theta(\bar{w})\in\LL(\M)$. Moreover, let $\mathrm{Q}\in\{\forall,\exists\}$ and $\star\in\{\wedge,\vee\}$. By the notation $\mathrm{Q}\overline{y_{p}} \  (\varphi_{p}(x,\overline{y_{p}},\overline{z_{p}}) \ \star \ \theta(\bar{w}))  $, we mean:
$$\mathrm{Q}y_0\cdots\mathrm{Q}y_{n(p)-1}\ (\varphi_p(x,\overline{y_p},\overline{z_p})\ \star\ \theta(\bar w)).$$
\end{nota}

\begin{dfn}
Assume $\M\models\zf$ and $\textbf{a},\textbf{b}\in M$ such that $\rk_{\textbf{a}}^{\M}(\textbf{b})=\infty$. We define $\mathcal{Q}:=\mathcal{Q}_{\textbf{a},\textbf{b}}^{\M}$ as follows:
\begin{itemize}
\item $p\in\mathcal{Q}$ iff $p:=\varphi(x,\bar{y},\bar{a})=\varphi_{p}(x,\overline{y_{p}},\overline{a_{p}})$, where:
\begin{itemize}
\item $\varphi(x,\bar{y},\bar{z})=\varphi_{p}(x,\overline{y_{p}},\overline{z_{p}})\in\LL(\M)$,
\item $\bar{a}\in^{\mathrm{lg}(\bar{z})}M$,
\item  $\overline{y_{p}}=\langle y_{l}: \ l<n(p)\rangle$ and  $\overline{z_{p}}=\langle z_{l}: \ l<m(p)\rangle$, and
\item $\rk_{\textbf{a}}^{\M}(X_{p})=\infty$, where
$$X_{p}:=\{d\in \textbf{b}: \ \exists \overline{y}_{p} \ \varphi(d,\overline{y}_{p},\bar{a})\} .$$
\end{itemize}
\item $p\leq_{\mathcal{Q}} q$ iff
\begin{itemize}
\item $n(p)\leq n(q)$,
\item $\overline{a_{p}}\trianglelefteq\overline{a_{q}}$, and
\item $\M\models \forall x,\overline{y_{q}} \ (\varphi_{q}(x,\overline{y_{q}},\overline{a_{q}})\rightarrow\varphi_{p}(x,\overline{y_{q}}\upharpoonright_{n(p)},\overline{a_{p}}))$
\end{itemize}
\end{itemize}
\end{dfn}

\begin{lem} \label{ranka}
	Suppose $\M\models\zf$ and $\textbf{a},\textbf{b}\in M$ such that $\rk_{\textbf{a}}^{\M}(\textbf{b})=\infty$, and $\mathcal{Q}:=\mathcal{Q}_{\textbf{a},\textbf{b}}^{\M}$.
	\begin{itemize}
	\item[(1)] If $p\in\mathcal{Q}$ and $l<\mathrm{lg}(\overline{y_{p}})$, then there exist some $c\in\e(\textbf{a})$ and some $q\in\mathcal{Q}$  such that $p\leq_{\mathcal{Q}}q$ and $\varphi_{q}(x,\overline{y_{q}},\overline{a_{q}})\vdash(y_{l}=c \ \vee \ y_{l}\notin\textbf{a})$.
	\item[(2)] If $p\in\mathcal{Q}$ and $\psi(x,\overline{y_{p}},\overline{z_{p}})\in\LL(\M)$, then $\varphi_{p}(x,\overline{y_{p}},\overline{a_{p}})\wedge\psi(x,\overline{y_{p}},\overline{a_{p}})\in\mathcal{Q}$ or $\varphi_{p}(x,\overline{y_{p}},\overline{a_{p}})\wedge\neg\psi(x,\overline{y_{p}},\overline{a_{p}})\in\mathcal{Q}$.
	\item[(3)] If $p\in \mathcal{Q}$ and $c\in M$, then there exists some $q\in \mathcal{Q}$ such that $p\leq_{\mathcal{Q}}q$, $m(q)=m(p)+1$, $\overline{a_{q}}=\overline{a_{p}}^{\frown}\langle c\rangle$, and $\varphi_{p}(x,\overline{y_{p}},\overline{z_{p}})\equiv\varphi_{q}(x,\overline{y_{q}},\overline{z_{q}})$.
	\item[(4)] If $p\in\mathcal{Q}$, $\psi(x_{0},z_{0},...,z_{k-1})\in\LL(\M)$, and $h:k\longrightarrow m(p)$, then there exists some $q\in \mathcal{Q}$ such that $p\leq_{\mathcal{Q}}q$, $n(q)=n(p)+1$, $m(p)=m(q)$, $\overline{a_{q}}=\overline{a_{p}}$, and 
	\[
\varphi_q(x,\overline{y_q},\overline{z_q})\vdash\left(\begin{array}{c}
	\varphi_p(x,\overline{y_p},\overline{z_p}) \ \wedge\\
	(\exists x_0\ \psi(x_0,z_{h(0)},\ldots,z_{h(k-1)})
	\rightarrow\psi(y_{n(p)},z_{h(0)},\ldots,z_{h(k-1)}))
\end{array}\right).
\]
	\end{itemize}
\end{lem}
\begin{proof}
We work in $\M$. First, we note the following:
\begin{itemize}
\item[(a)] If $X\subseteq Z$ and $\rk_{\textbf{a}}(X)=\infty$, then $\rk_{\textbf{a}}(Z)=\infty$. In fact, by induction on $\alpha$ one sees that $\alpha\leq\rk_{\textbf{a}}(X)$ implies $\alpha\leq\rk_{\textbf{a}}(Z)$, by restricting a function on $Z$ to $X$.
\item[(b)] If $\rk_{\textbf{a}}(X)=\infty$ and $f:X\longrightarrow\PP(\textbf{a})\setminus\{\emptyset\}$, then there exists some $c\in\textbf{a}$ such that $X_c:=\{d\in X:c\in f(d)\}$ has rank $\infty$. Otherwise, by Replacement, there exists an ordinal $\alpha\geq 1$ such that $\rk_{\textbf{a}}(X_c)<\alpha$ for every $c\in\textbf{a}$. Hence, by the definition of the rank, $\rk_{\textbf{a}}(X)<\alpha+1$, a contradiction. Here we use that the relation $\alpha\leq\rk_{\textbf{a}}(X)$ is first-order definable (by recursion on $\alpha+1$ on the subsets of $X$), and thus so is the assertion $\rk_{\textbf{a}}(X)=\infty$.
\item[(c)] If $X=X_0\cup X_1$ and $\rk_{\textbf{a}}(X)=\infty$, then $\rk_{\textbf{a}}(X_0)=\infty$ or $\rk_{\textbf{a}}(X_1)=\infty$. To see this, fix distinct $c_0,c_1\in\textbf{a}$ and apply (b) to the function assigning $\{c_0\}$ to the members of $X_0$ and $\{c_1\}$ to the members of $X_1\setminus X_0$. Then apply (a).
\end{itemize}
Now we prove the lemma.
\begin{itemize}
\item[(1)] Fix $p\in\mathcal{Q}$ and $l<n(p)$. Let
\begin{align*}
X_0&=\{d\in\textbf{b}:\exists\overline{y_p}\ (\varphi_p(d,\overline{y_p},\overline{a_p})\wedge y_l\notin\textbf{a})\},\\
X_1&=\{d\in\textbf{b}:\exists\overline{y_p}\ (\varphi_p(d,\overline{y_p},\overline{a_p})\wedge y_l\in\textbf{a})\}.
\end{align*}
Since $X_p=X_0\cup X_1$, by (c), at least one of $X_0,X_1$ has rank $\infty$. If $\rk_{\textbf{a}}(X_0)=\infty$, take any $c\in\e(\textbf{a})$ and extend $p$ by $y_l\notin\textbf{a}$. Otherwise, $\rk_{\textbf{a}}(X_1)=\infty$. In $\M$ define $f:X_1\longrightarrow\PP(\textbf{a})\setminus\{\emptyset\}$ by
$$f(d)=\{c\in\textbf{a}:\exists\overline{y_p}\ (\varphi_p(d,\overline{y_p},\overline{a_p})\wedge y_l=c)\}.$$
By (b), for some $c\in\e(\textbf{a})$ the set $\{d\in X_1:c\in f(d)\}$ has rank $\infty$. Hence extending $p$ by $y_l=c$ gives a condition as required. In either case we append $\textbf{a},c$ to the tuple of parameters if needed.
\item[(2)] Let:
\begin{center}
$q_0:=\varphi_p(x,\overline{y_p},\overline{a_p})\wedge\psi(x,\overline{y_p},\overline{a_p})$, and\\
$q_1:=\varphi_p(x,\overline{y_p},\overline{a_p})\wedge\neg\psi(x,\overline{y_p},\overline{a_p})$.
\end{center}
Since $X_p=X_{q_0}\cup X_{q_1}$, by (c), $q_0\in\mathcal{Q}$ or $q_1\in\mathcal{Q}$.
\item[(3)] Let $q:=\varphi_{q}(x,\overline{y_{q}},\overline{a_{q}})$, where
\begin{itemize}
	\item $n(q):=n(p)$ and $m(q):=m(p)+1$,
	\item $\overline{z_{q}}:=\overline{z_{p}}^{\frown}\langle z_{m(p)}\rangle$,
	\item $\overline{a_{q}}:=\overline{a_{p}}^{\frown}\langle c\rangle$, and
	\item $\varphi_{q}(x,\overline{y_{q}},\overline{z_{q}}):= \ (\varphi_{p}(x,\overline{y_{p}},\overline{z_{p}}) \ \wedge \ z_{m(p)} = z_{m(p)})$.
\end{itemize}
Clearly, $q$ is as required.
\item[(4)]  Let $q:=\varphi_{q}(x,\overline{y_{q}},\overline{a_{q}})$, where
\begin{itemize}
	\item $n(q):=n(p)+1$ and $m(q):=m(p)$,
	\item $\overline{y_{q}}:=\overline{y_{p}}^{\frown}\langle y_{n(p)}\rangle$
	\item $\overline{z_{q}}:=\overline{z_{p}}$,
	\item $\overline{a_{q}}:=\overline{a_{p}}$, and
	\item $\varphi_{q}(x,\overline{y_{q}},\overline{z_{q}})$ is defined as
$$\varphi_{p}(x,\overline{y_{p}},\overline{z_{p}}) \ \wedge \ (\exists x_{0} \ \psi(x_{0},z_{h(0)},...,z_{h(k-1)})\rightarrow\psi(y_{n(p)},z_{h(0)},...,z_{h(k-1)})).$$
\end{itemize}
Clearly, $X_q=X_p$, so $q\in\mathcal{Q}$ and it satisfies the required condition in clause (4) of the lemma.
\end{itemize}
\end{proof}

Before continuing, we introduce a notation which will be used below repeatedly.
\begin{nota}
Assume  $\M$ is a countable model of $\zf$ and $\Gamma=\{(a_i,Y_{i}^{1},Y_{i}^{2}): {i<l_{*}}\}.$
 By
 $\oplus(\M,\Gamma)$ we mean the following:
	\begin{enumerate}
\item $l_* \leq \omega$,

\item $a_i\in M$,

\item $Y_i^1,Y_i^2\subseteq\e(a_i)$ are disjoint, and

\item no
$b\in M$ satisfies
$Y_i^1\subseteq\e(b)$ and $Y_i^2\cap\e(b)=\varnothing$.
\end{enumerate}
\end{nota}

\begin{lem}\label{rk}
Suppose $\M$ is a countable model of $\zf$, $\textbf{a},\textbf{b}\in M$ are such that  ${\M\models \textbf{a}\text{ is not finite}}$  and $\rk_{\textbf{a}}^{\M}(\textbf{b})=\infty$. Then there exists some countable model $\N$ of $\zf$ such that $\M\prec_{\textbf{a}}^{\rk}\N$ and $\e(\textbf{b})\neq\en(\textbf{b})$. Moreover, if $\Gamma=\{(a_i,Y_i^1,Y_i^2):i<l_*\}$ and $\oplus(\M,\Gamma)$ holds, then we can choose $\N$ such that
$\oplus(\N,\Gamma)$ holds.
\end{lem}
\begin{proof}
Let $\mathcal{Q}:=\mathcal{Q}^{\M}_{\textbf{a},\textbf{b}}$. Let $p_0\in\mathcal{Q}$ be given by $x\in\textbf{b}$. We work with conditions extending $p_0$. Let $\LL:=\LL_{\mathrm{set}}(\M)\cup\{\textbf{d},d_0,d_1,\ldots\}$, where $\textbf{d},d_0,d_1,\ldots$ are new constants. If the moreover hypothesis is not given, take $\Gamma=\emptyset$. For each $i<l_*$ let
$$\textbf{q}_i(u):=\{c\in u:c\in Y_i^1\}\cup\{c\notin u:c\in Y_i^2\},$$
and let
$$\textbf{q}_{\textbf{a}}(u):=\{u\in\textbf{a}\}\cup\{u\neq c:c\in\e(\textbf{a})\}.$$
Given an $\LL$-formula $\psi(u)$ and one of the above types, let $D$ be the set of all $p\in\mathcal{Q}$ extending $p_0$ such that
$$\D(\M)+\varphi_p(\textbf{d},d_0,\ldots,d_{n(p)-1},\overline{a_p})\vdash\neg\exists u\,\psi(u),$$
or for some formula $\theta(u)$ in the type,
$$\D(\M)+\varphi_p(\textbf{d},d_0,\ldots,d_{n(p)-1},\overline{a_p})\vdash\exists u\ (\psi(u)\wedge\neg\theta(u)).$$
We show that each such set is dense above $p_0$ in $\mathcal{Q}$.

Fix $p\in\mathcal{Q}$ extending $p_0$. By adding dummy variables and parameters, without changing $X_p$, we may assume that $\psi(u)$ is of the form $\psi(u,\textbf{d},d_0,\ldots,d_{n(p)-1},\overline{a_p})$. We write $\psi(u,x,\overline{y_p},\overline{a_p})$ for the corresponding formula. By Lemma \ref{ranka}(2), either
$$\varphi_p(x,\overline{y_p},\overline{a_p})\wedge\neg\exists u\,\psi(u,x,\overline{y_p},\overline{a_p})\in\mathcal{Q},$$
or
$$\varphi_p(x,\overline{y_p},\overline{a_p})\wedge\exists u\,\psi(u,x,\overline{y_p},\overline{a_p})\in\mathcal{Q}.$$
In the former case we are done. In the latter case, replacing $p$ by the latter condition, we may assume that
$$\M\models\forall x\,\forall\overline{y_p}\ (\varphi_p(x,\overline{y_p},\overline{a_p})\rightarrow\exists u\,\psi(u,x,\overline{y_p},\overline{a_p})).$$
In what follows, additional parameters are added to the corresponding conditions as in Lemma \ref{ranka}(3).

\textit{Claim 1.} $D$ is dense above $p_0$ for each $\textbf{q}_i(u)$, $i<l_*$.

\textit{Proof of Claim 1.} By (c) in the proof of Lemma \ref{ranka}, for every $c\in\e(a_i)$ at least one of the formulas
\begin{align*}
&\varphi_p(x,\overline{y_p},\overline{a_p})\wedge\exists u\ (\psi(u,x,\overline{y_p},\overline{a_p})\wedge c\in u),\\
&\varphi_p(x,\overline{y_p},\overline{a_p})\wedge\exists u\ (\psi(u,x,\overline{y_p},\overline{a_p})\wedge c\notin u)
\end{align*}
is a condition in $\mathcal{Q}$ (the two corresponding sets cover $X_p$). Since the assertion that the rank of a set is $\infty$ is first-order definable, by Separation there exists some $b\in M$ such that $\e(b)$ consists of those $c\in\e(a_i)$ for which the first formula is a condition. Suppose no extension of $p$ belongs to $D$. Then for every $c\in Y_i^1$ the second formula is not a condition, and for every $c\in Y_i^2$ the first formula is not a condition. Hence $Y_i^1\subseteq\e(b)$ and $Y_i^2\cap\e(b)=\emptyset$, contradicting $\oplus(\M,\Gamma)$.
\hfill $\square$

\textit{Claim 2.} $D$ is dense above $p_0$ for $\textbf{q}_{\textbf{a}}(u)$.

\textit{Proof of Claim 2.} Extend $p$ by adding a new variable $y_{n(p)}$ and conjoining $\psi(y_{n(p)},x,\overline{y_p},\overline{a_p})$ to $\varphi_p$. This gives a condition, since the corresponding set is $X_p$. By Lemma \ref{ranka}(1), extend this condition so that for some $c\in\e(\textbf{a})$ the new formula implies $y_{n(p)}=c$ or $y_{n(p)}\notin\textbf{a}$, and by Lemma \ref{ranka}(2) decide which of these two statements holds. Thus we obtain an extension of $p$ in $D$.
\hfill $\square$

Furthermore, for every $c\in M$ let
$$D_c:=\{p\in\mathcal{Q}:p_0\leq_{\mathcal{Q}}p\text{ and }\M\models\forall x\,\forall\overline{y_p}\ (\varphi_p(x,\overline{y_p},\overline{a_p})\rightarrow x\neq c)\}.$$
Since $\rk_{\textbf{a}}(\{c\})<\infty$, by Lemma \ref{ranka}(2), $D_c$ is dense above $p_0$. Since there are only countably many of the above dense sets, choose a filter $G$ on $\mathcal{Q}$ containing $p_0$ and meeting all of them. Consider the following set of $\LL$-sentences:
$$\D(\M)\cup\{\varphi_p(\textbf{d},d_0,\ldots,d_{n(p)-1},\overline{a_p}):p\in G\}.$$
As $G$ is a filter, this set of sentences is finitely satisfiable, and hence consistent. By the choice of $G$, $\textbf{q}_{\textbf{a}}(u)$ and all the $\textbf{q}_i(u)$, $i<l_*$, are non-isolated over this set of sentences: a formula isolating one of these types would contradict the corresponding requirement on $G$. By the Omitting Types Theorem, let $\N$ be a countable model of this set of sentences omitting all these types. So $\M\preceq\N$, and since $\N$ omits $\textbf{q}_{\textbf{a}}(u)$, we have $\e(\textbf{a})=\en(\textbf{a})$, which implies $\M\preceq_{\textbf{a}}^{\rk}\N$ (by considering the injective functions into $\textbf{a}$ in $\M$). Since $p_0\in G$ and $G$ meets $D_c$ for every $c\in M$, we have $\textbf{d}^{\N}\in\en(\textbf{b})\setminus\e(\textbf{b})$, so $\M\prec_{\textbf{a}}^{\rk}\N$. Finally, since $\N$ omits $\textbf{q}_i(u)$ for all $i<l_*$, we have $\oplus(\N,\Gamma)$.
\end{proof}

\begin{con}
For the rest of this section, we work with models of $\zf+\mathrm{AC}_{\aleph_0}$.
\end{con}

\begin{dfn}
Suppose $\M$ is a model of $\zf+\mathrm{AC}_{\aleph_0}$ and $a\in M$ such that $\M\models |a|>\aleph_{0}$.
\begin{itemize}
\item $\mathrm{seq}_{\omega}(a):=\{\bar{d}\in M: \ \M\models\bar{d}\in^{\omega}a\}$.
\item $\bar{b}\leq_{*}\bar{d}$ iff $\M$ satisfies "\textit{There exists some increasing $ h:\omega\longrightarrow\omega$ such that  $b_{l}=d_{h(l)} $ for all $l<\omega$}".
\item $\mathfrak{seq}_{\omega}(a)$ is the set of all $X\subseteq\mathrm{seq}_{\omega}(a)$ such that $X=\e(b)$ for some $b\in M$ and $\M\models\forall \bar{b}\in^{\omega}a \ \exists\bar{d}\in b \  \bar{b}\leq_{*}\bar{d}$.
\end{itemize}
\end{dfn}

In the following three lemmas, sets and sequences in $\M$ are identified with their extensions when convenient; in expressions involving an $\omega$-sequence in $\M$, the indices range over $\e(\omega)$, and the sequence constructions are performed in $\M$.

\begin{lem}\label{secup}
Suppose $\M$ is a model of $\zf+\mathrm{AC}_{\aleph_0}$ and $a\in M$ such that $\M\models |a|>\aleph_{0}$. If $X\in \mathfrak{seq}_{\omega}(a)$ and $X=\bigcup_{n<\omega}X_{n}$ for some $\langle X_{n}: \ n<\omega\rangle\in M$, then there exists some $n<\omega$ such that $X_{n}\in\ \mathfrak{seq}_{\omega}(a)$.
\end{lem}
\begin{proof}
Suppose not. So the $\omega$-sequence $\langle Z_{n}: \ n<\omega\rangle$ exist in $M$ such that for every $n<\omega$ it holds that:
$$Z_{n}:=\{(n,\bar{b}): \ \M\models (\bar{b}\in^{\omega}a \ \wedge \ \forall \bar{d}\in X_{n} \ \neg \bar{b}\leq_{*}\bar{d}  )\}\neq\emptyset. $$
Since $\M\models\mathrm{AC}_{\aleph_{0}} $, we can choose an $\omega$-sequence $\langle\bar{b}_{n}: \ n<\omega\rangle$  in $M$ such that $(n,\bar{b}_{n})\in Z_{n}$  for all $n<\omega$. Now, let $\bar{b}\in M$ and $\langle h_{n}: \ n<\omega\rangle$ be a sequence of increasing functions from $\omega$ to $\omega$ in $\M$ such that $b_{h_{n}(l)}=b_{n,l}$ for all $l<\omega$. Then, by applying the definition of $X\in\mathfrak{seq}_{\omega}(a)$ for $\bar{b}$, we get some $\bar{d}\in X$ and some increasing function $h:\omega\longrightarrow\omega$ in $M$ such that $b_{l}=d_{h(l)}$ for all $l<\omega$. As a result, there exists some $n<\omega$ such that $\bar{d}\in X_{n}$. But this contradicts the assumption that $X_{n}\notin\mathfrak{seq}_{\omega}(a)$ (since $d_{h(h_n(l))}=b_{n,l}$ for all $l<\omega$).

\end{proof}

\begin{lem}\label{seqlem}
	Suppose $\M\models\zf+\mathrm{AC}_{\aleph_0}$ and $\textbf{a}\in M$ satisfies $\M\models|\textbf{a}|>\aleph_0$. Then:
	\begin{itemize}
		\item[(1)] $\mathfrak{seq}_{\omega}(\textbf{a})\neq\emptyset$; in fact $\mathrm{seq}_{\omega}(\textbf{a})\in\mathfrak{seq}_{\omega}(\textbf{a})$.
		\item[(2)] If $\bar{d}_{0}\in^{\omega}\textbf{a}$ and $X\in\mathfrak{seq}_\omega(\textbf{a})$, then $X_{\bar{d}_{0}}:=\{\bar{d}\in X:\ \ \bar{d}_{0}\leq_{*}\bar{d}\}\in\mathfrak{seq}_{\omega}(\textbf{a})$.
		\item[(3)] If $X\in \mathfrak{seq}_{\omega}(\textbf{a})$ and $b\in \textbf{a}$ then there exists some $n<\omega$ such that \\ ${X_{[n,b]}:=\{\bar{d}\in X: \ d_{n}=b\}\in\mathfrak{seq}_{\omega}(\textbf{a})}$.
	\end{itemize}
\end{lem}
\begin{proof}
	Part (1) follows from the definition. For (2), interleave any given sequence with $\bar d_0$ and take a member of $X$ having the resulting sequence as a subsequence. In order to prove part (3), let $\bar{d}_{0}:=\langle b : \ n<\omega\rangle$. So by part (2) of this Lemma $X_{\bar{d}_{0}}\in\mathfrak{seq}_\omega(\textbf{a})$. Now, let $X_{n}:=\{\bar{d}\in X_{\bar{d}_{0}}:\ d_{n}=b\}$. As a result, $X_{\bar{d}_{0}}=\bigcup_{n<\omega}X_{n}$. By the previous lemma, some $X_n$ belongs to $\mathfrak{seq}_\omega(\textbf{a})$, and hence so does its superset $X_{[n,b]}$.
\end{proof}

\begin{dfn}
	Assume $\M\models\zf+\mathrm{AC}_{\aleph_0}$ and $\textbf{a}\in M$ such that $\M\models |\textbf{a}|>\aleph_{0}$. We define $\mathcal{Q}:=\mathcal{Q}_{\textbf{a}}^{\M}$ as follows:
	\begin{itemize}
		\item $p\in\mathcal{Q}$ iff $p:=\varphi(x,\bar{y},\bar{a})=\varphi_{p}(x,\overline{y_{p}},\overline{a_{p}})$, where:
		\begin{itemize}
			\item $\varphi(x,\overline{y_{p}},\overline{z_{p}})=\varphi_{p}(x,\bar{y},\bar{z})\in\LL(\M)$,
			\item $\bar{a}\in^{\mathrm{lg}(\bar{z})}M$ and $a_{0}=\textbf{a}$,
			\item  $\overline{y_{p}}=\langle y_{l}: \ l<n(p)\rangle$ and $\overline{z_{p}}=\langle z_{l}: \ l<m(p)\rangle$,
			\item $\M\models\forall x\ \forall\overline{y_p}\ (\varphi_p(x,\overline{y_p},\overline{a_p})\rightarrow x\in^\omega\textbf{a}) $, and
			\item $Y_{p}\in\mathfrak{seq}_{\omega}(\textbf{a})$, where:
			$$Y_{p}:=\{d\in\mathrm{seq}_{\omega}(\textbf{a}): \ \M\models\exists \overline{y_{p}} \ \varphi_{p}(d,\overline{y_{p}},\overline{a_{p}})\}.$$
		\end{itemize}
		\item $p\leq_{\mathcal{Q}} q$ iff
		\begin{itemize}
			\item $n(p)\leq n(q)$,
			\item $\bar{a_{p}}\trianglelefteq\bar{a_{q}}$, and
			\item $\M\models \forall x,\overline{y_{q}} \ (\varphi_{q}(x,\overline{y_{q}},\overline{a_{q}})\rightarrow\varphi_{p}(x,\overline{y_{q}}\upharpoonright_{n(p)},\overline{a_{p}}))$.
		\end{itemize}
	\end{itemize}
\end{dfn}

\begin{lem}\label{seqfor}
	Suppose $\M\models\zf+\mathrm{AC}_{\aleph_0}$, $\mathcal{Q}:=\mathcal{Q}_{\textbf{a}}^{\M}$, and $\textbf{a}\in M$ such that $\M\models |\textbf{a}|>\aleph_{0}$.
	\begin{itemize}
		\item[(1)] If $p\in\mathcal{Q} $, $c\in\e(\textbf{a})$, then there exists some $q\in \mathcal{Q}$  such that $p\leq_{\mathcal{Q}}q$ and $\varphi_{q}(x,\overline{y_{q}},\overline{a_{q}})\vdash (\varphi_{p}(x,\overline{y_{p}},\overline{a_{p}}) \ \wedge \ c\in\mathrm{range}(x))$.
		\item[(2)] If $p\in\mathcal{Q}$ and $\psi(x,\overline{y_{p}},\overline{z_{p}})\in\LL(\M)$, then $\varphi_{p}(x,\overline{y_{p}},\overline{a_{p}})\wedge\psi(x,\overline{y_{p}},\overline{a_{p}})\in\mathcal{Q}$ or $\varphi_{p}(x,\overline{y_{p}},\overline{a_{p}})\wedge\neg\psi(x,\overline{y_{p}},\overline{a_{p}})\in\mathcal{Q}$.
		\item[(3)] If $p\in \mathcal{Q}$ and $c\in M$, then there exists some $q\in \mathcal{Q}$ such that $p\leq_{\mathcal{Q}}q$, $m(q)=m(p)+1$, $\overline{a_{q}}=\overline{a_{p}}^{\frown}\langle c\rangle$, and $\varphi_{p}(x,\overline{y_{p}},\overline{z_{p}})\equiv\varphi_{q}(x,\overline{y_{q}},\overline{z_{q}})$.
		\item[(4)] If $p\in\mathcal{Q}$, $\psi(x_{0},z_{0},...,z_{k-1})\in\LL(\M)$, and $h:k\longrightarrow m(p)$, then there exists some $q\in \mathcal{Q}$ such that $p\leq_{\mathcal{Q}}q$, $n(q)=n(p)+1$, $m(p)=m(q)$, $\overline{a_{q}}=\overline{a_{p}}$, and 
		\[
\varphi_q(x,\overline{y_q},\overline{z_q})\vdash\left(\begin{array}{c}
	 \varphi_p(x,\overline{y_p},\overline{z_p})\ \wedge\\
	(\exists x_0\ \psi(x_0,z_{h(0)},\ldots,z_{h(k-1)})
	\rightarrow\psi(y_{n(p)},z_{h(0)},\ldots,z_{h(k-1)}))
\end{array}\right).
\]
	\end{itemize}
\end{lem}
\begin{proof}
\begin{itemize}
	\item[(1)] Let  $q:=\varphi_{q}(x,\overline{y_{q}},\overline{a_{q}})$, where
	\begin{itemize}
		\item $n(q):=n(p)$ and $m(q):=m(p)+1$,
		\item $\overline{z_{q}}:=\overline{z_{p}}^{\frown}\langle z_{m(p)}\rangle$,
		\item $\overline{a_{q}}:=\overline{a_{p}}^{\frown}\langle c\rangle$, and
		\item $\varphi_{q}(x,\overline{y_{q}},\overline{z_{q}}):= \ (\varphi_{p}(x,\overline{y_{p}},\overline{z_{p}}) \ \wedge \ (z_{m(p)}\in\mathrm{range}(x)))$.
	\end{itemize}
	Clearly, $q$ satisfies clause (1) of the lemma. So it suffices to prove that $q\in\mathcal{Q}$; i.e. $Y_{q} \in\mathfrak{seq}_{\omega}(\textbf{a})$. Since $(Y_p)_{[n,c]}\subseteq Y_q$ for every $n<\omega$, so by Lemma \ref{seqlem}(3), we are done.
	\item[(2)] Let:
	\begin{center}
		$q_{0}:=\varphi_{p}(x,\overline{y_{p}},\overline{a_{p}})\wedge\psi(x,\overline{y_{p}},\overline{a_{p}})$, and\\
		$q_{1}:=\varphi_{p}(x,\overline{y_{p}},\overline{a_{p}})\wedge \neg\psi(x,\overline{y_{p}},\overline{a_{p}})$.
	\end{center}
As a result, we have $Y_{p}=Y_{q_{0}}\cup Y_{q_{1}}$. So by Lemma \ref{secup}, $q_{0}\in\mathcal{Q}$ or   $q_{1}\in\mathcal{Q}$.
	\item[(3)] Let $q:=\varphi_{q}(x,\overline{y_{q}},\overline{a_{q}})$, where
	\begin{itemize}
		\item $n(q):=n(p)$ and $m(q):=m(p)+1$,
		\item $\overline{z_{q}}:=\overline{z_{p}}^{\frown}\langle z_{m(p)}\rangle$,
		\item $\overline{a_{q}}:=\overline{a_{p}}^{\frown}\langle c\rangle$, and
		\item $\varphi_{q}(x,\overline{y_{q}},\overline{z_{q}}):= \ (\varphi_{p}(x,\overline{y_{p}},\overline{z_{p}}) \ \wedge \ z_{m(p)} = z_{m(p)})$.
	\end{itemize}
	Clearly, $q$ is as required.
	\item[(4)]  Let $q:=\varphi_{q}(x,\overline{y_{q}},\overline{a_{q}})$, where
	\begin{itemize}
		\item $n(q):=n(p)+1$ and $m(q):=m(p)$,
		\item $\overline{y_{q}}:=\overline{y_{p}}^{\frown}\langle y_{n(p)}\rangle$
		\item $\overline{z_{q}}:=\overline{z_{p}}$,
		\item $\overline{a_{q}}:=\overline{a_{p}}$, and
		\item 
$\varphi_q(x,\overline{y_q},\overline{z_q}):=\left(\begin{array}{c}
	\varphi_p(x,\overline{y_p},\overline{z_p}) \ \wedge\\
	 (\exists x_0\ \psi(x_0,z_{h(0)},\ldots,z_{h(k-1)})
	\rightarrow\psi(y_{n(p)},z_{h(0)},\ldots,z_{h(k-1)}))
\end{array}\right)
.$
	\end{itemize}
	
	$q$ satisfies clause (4) of the lemma. Moreover, it is easy to see that ${Y_{q}= Y_{p} \in\mathfrak{seq}_{\omega}(\textbf{a})}$, so $q\in\mathcal{Q}$.
\end{itemize}
\end{proof}

\begin{lem}\label{rkomega}\label{auxwhole}
Suppose $\M$ is a countable model of $\zf+\mathrm{AC}_{\aleph_0}$, $\Gamma=\{(a_i,Y_i^1,Y_i^2):i<l_*\}$, $\oplus(\M,\Gamma)$ holds, and $C\subseteq M$ is not parametrically definable in $\M$. Then there exist some countable model $\N$ of $\zf+\mathrm{AC}_{\aleph_0}$ and some $c\in N$ such that:
\begin{itemize}
\item $\M\prec_\omega^{\rk}\N$,
\item $\N\models |c|=\aleph_0$,
\item $M\subseteq\en(c)$, and
\item $\oplus(\N,\Gamma^+)$ holds, where $\Gamma^+=\Gamma\cup\{(c,C,M\setminus C)\}$.
\end{itemize}
\end{lem}
\begin{proof}
We define $\mathcal{Q}$ as in the definition of $\mathcal{Q}_{\textbf{a}}^{\M}$, but without fixing a set $\textbf{a}$. More precisely, we omit the requirement $a_0=\textbf{a}$, require that $\varphi_p(x,\overline{y_p},\overline{z_p})$ implies that $x$ is an $\omega$-sequence, and put
$$Y_p:=\{d\in M:\ \M\models \exists\overline{y_p}\ \varphi_p(d,\overline{y_p},\overline{a_p})\}.$$
In place of $Y_p\in\mathfrak{seq}_\omega(\textbf{a})$, we require that
\begin{equation*}\tag{$\ast$}
\M\models\forall\bar b\ \bigl(\bar b\text{ is an }\omega\text{-sequence}\ \longrightarrow\ \exists x\,\exists\overline{y_p}\ (\bar b\leq_* x\ \wedge\ \varphi_p(x,\overline{y_p},\overline{a_p}))\bigr).
\end{equation*}
The order on $\mathcal{Q}$ is defined as before. Clearly, $\mathcal{Q}\neq\emptyset$. Note that, for each fixed formula $\varphi_p$, $(\ast)$ is a first-order assertion in $\M$ with parameters $\overline{a_p}$.

We first note that the argument of Lemma~\ref{secup} applies also in this case. Indeed, suppose $X\subseteq M$ is a parametrically definable set of $\omega$-sequences in $\M$ satisfying the requirement in $(\ast)$, i.e., every $\omega$-sequence in $\M$ is a subsequence of some member of $X$. Suppose that $X=\bigcup_{n\in\e(\omega)}X_n$, where the $X_n$'s are defined in $\M$ by a single formula with parameter $n$ (and possibly other fixed parameters from $M$). If no $X_n$ satisfies the same requirement, then in $\M$, for every $n<\omega$ there exists an $\omega$-sequence $\bar b_n$ such that no member of $X_n$ has $\bar b_n$ as a subsequence. By Collection and $\mathrm{AC}_{\aleph_0}$ in $\M$, we can choose $\langle\bar b_n:n<\omega\rangle\in M$. In $\M$, choose an $\omega$-sequence $\bar b$ such that $\bar b_n\leq_*\bar b$ for every $n<\omega$, as in the proof of Lemma~\ref{secup}. Take $d\in X$ such that $\bar b\leq_*d$. Then $d\in X_n$ for some $n\in\e(\omega)$ and $\bar b_n\leq_*d$, a contradiction. In particular, the same conclusion holds for a union of two parametrically definable sets. Thus Lemma~\ref{seqfor}(2) holds for $\mathcal{Q}$ as well. Moreover, adding dummy variables and parameters to a condition does not change $Y_p$.

Let $\LL:=\LL_{\mathrm{set}}(\M)\cup\{\textbf{d},d_0,d_1,\ldots\}$, where $\textbf{d},d_0,d_1,\ldots$ are new constants. For each $i<l_*$ let
$$\textbf{q}_i(u):=\{c\in u:c\in Y_i^1\}\cup\{c\notin u:c\in Y_i^2\},$$
and let
\begin{align*}
\textbf{q}(u)&:=\{c\in u:c\in C\}\cup\{c\notin u:c\in M\setminus C\},\\
\textbf{q}_\omega(u)&:=\{u\in\omega\}\cup\{u\neq c:c\in\e(\omega)\}.
\end{align*}
Given an $\LL$-formula $\psi(u)$ and one of the above types, let $D$ be the set of all $p\in\mathcal{Q}$ such that
$$\D(\M)+\varphi_p(\textbf{d},d_0,\ldots,d_{n(p)-1},\overline{a_p})\vdash\neg\exists u\,\psi(u),$$
or for some formula $\theta(u)$ in the type,
$$\D(\M)+\varphi_p(\textbf{d},d_0,\ldots,d_{n(p)-1},\overline{a_p})\vdash\exists u\ (\psi(u)\wedge\neg\theta(u)).$$
We show that each such set is dense in $\mathcal{Q}$.

Fix $p\in\mathcal{Q}$. By adding dummy variables and parameters, without changing $Y_p$, we may assume that $\psi(u)$ is of the form $\psi(u,\textbf{d},d_0,\ldots,d_{n(p)-1},\overline{a_p})$. As before, we write $\psi(u,x,\overline{y_p},\overline{a_p})$ for the corresponding formula. By the above observation, either
$$\varphi_p(x,\overline{y_p},\overline{a_p})\wedge\neg\exists u\,\psi(u,x,\overline{y_p},\overline{a_p})\in\mathcal{Q},$$
or
$$\varphi_p(x,\overline{y_p},\overline{a_p})\wedge\exists u\,\psi(u,x,\overline{y_p},\overline{a_p})\in\mathcal{Q}.$$
In the former case we are done. In the latter case, replacing $p$ by the latter condition, we may assume that
$$\M\models\forall x\,\forall\overline{y_p}\ (\varphi_p(x,\overline{y_p},\overline{a_p})\rightarrow\exists u\,\psi(u,x,\overline{y_p},\overline{a_p})).$$
In what follows, additional parameters are added to the corresponding conditions as in Lemma~\ref{seqfor}(3).

\textit{Claim 1.} The set $D$ is dense in $\mathcal{Q}$ for each of the types $\textbf{q}_i(u)$ and for $\textbf{q}(u)$.

\textit{Proof of Claim 1.} For every $c\in M$, at least one of the following formulas is a condition:
\begin{align*}
&\varphi_p(x,\overline{y_p},\overline{a_p})\wedge\exists u\ (\psi(u,x,\overline{y_p},\overline{a_p})\wedge c\in u),\\
&\varphi_p(x,\overline{y_p},\overline{a_p})\wedge\exists u\ (\psi(u,x,\overline{y_p},\overline{a_p})\wedge c\notin u).
\end{align*}
Indeed, the union of the corresponding sets of $\omega$-sequences is $Y_p$. Moreover, by $(\ast)$ the set
$$\{c\in M:\ \varphi_p(x,\overline{y_p},\overline{a_p})\wedge\exists u\ (\psi(u,x,\overline{y_p},\overline{a_p})\wedge c\in u)\in\mathcal{Q}\}$$
is parametrically definable in $\M$.

Fix $i<l_*$. If no extension of $p$ belongs to $D$ for the type $\textbf{q}_i(u)$, then for every $c\in Y_i^1$ the second formula above is not a condition, and for every $c\in Y_i^2$ the first formula above is not a condition. Thus the displayed parametrically definable set includes $Y_i^1$ and is disjoint from $Y_i^2$. By Separation on $a_i$ in $\M$, there is some $b\in M$ such that $Y_i^1\subseteq\e(b)$ and $Y_i^2\cap\e(b)=\emptyset$, contradicting $\oplus(\M,\Gamma)$.

Similarly, if no extension of $p$ belongs to $D$ for the type $\textbf{q}(u)$, then the displayed parametrically definable set includes $C$ and is disjoint from $M\setminus C$. Hence it is equal to $C$, contradicting the assumption that $C$ is not parametrically definable in $\M$.

\hfill \textit{\qed End of the proof of Claim 1}\\

\textit{Claim 2.} The set $D$ is dense in $\mathcal{Q}$ for $\textbf{q}_\omega(u)$.

\textit{Proof of Claim 2.} If
$$\varphi_p(x,\overline{y_p},\overline{a_p})\wedge\exists u\ (\psi(u,x,\overline{y_p},\overline{a_p})\wedge u\notin\omega)$$
is a condition, then it belongs to $D$, and we are done. Otherwise, by the above observation we may extend $p$ by
$$\varphi_p(x,\overline{y_p},\overline{a_p})\wedge\exists u\ (\psi(u,x,\overline{y_p},\overline{a_p})\wedge u\in\omega).$$
Thus, without loss of generality,
$$\M\models\forall x\,\forall\overline{y_p}\ (\varphi_p(x,\overline{y_p},\overline{a_p})\rightarrow\exists u\in\omega\ \psi(u,x,\overline{y_p},\overline{a_p})).$$
The sets
$$\{d\in Y_p:\M\models\exists\overline{y_p}\ (\varphi_p(d,\overline{y_p},\overline{a_p})\wedge\psi(c,d,\overline{y_p},\overline{a_p}))\},\qquad c\in\e(\omega),$$
are defined in $\M$ by a single formula with parameter $c$, and their union is $Y_p$. By the above observation, there exists some $c\in\e(\omega)$ such that the corresponding set satisfies the requirement in $(\ast)$. Hence
$$\varphi_p(x,\overline{y_p},\overline{a_p})\wedge\exists u\ (\psi(u,x,\overline{y_p},\overline{a_p})\wedge u=c)$$
is a condition extending $p$ and belonging to $D$.

\hfill \textit{\qed End of the proof of Claim 2}\\

Furthermore, for every $c\in M$ let
$$D_c:=\{p\in\mathcal{Q}:\M\models\forall x\,\forall\overline{y_p}\ (\varphi_p(x,\overline{y_p},\overline{a_p})\rightarrow c\in\mathrm{range}(x))\}.$$
To see that $D_c$ is dense, let $p\in\mathcal{Q}$. For every $\omega$-sequence $\bar b\in M$, choose in $\M$ an $\omega$-sequence having both $\bar b$ and the constant sequence with value $c$ as subsequences. By $(\ast)$, there is some $d\in Y_p$ having this sequence as a subsequence. In particular, $\bar b\leq_*d$ and $c\in\mathrm{range}(d)$. Thus extending $p$ by $c\in\mathrm{range}(x)$ gives a condition in $D_c$.

Since $\mathcal{Q}$ is nonempty and there are only countably many of the above dense sets, choose a filter $G$ on $\mathcal{Q}$ meeting all of them. Consider the following set of $\LL$-sentences:
$$\D(\M)\cup\{\varphi_p(\textbf{d},d_0,\ldots,d_{n(p)-1},\overline{a_p}):p\in G\}.$$
As $G$ is a filter, this set of sentences is finitely satisfiable, and hence consistent. By the choice of $G$, $\textbf{q}_\omega(u)$, $\textbf{q}(u)$ and $\textbf{q}_i(u)$ for all $i<l_*$ are non-isolated over this set of sentences. By the Omitting Types Theorem, let $\N$ be a countable model of this set of sentences omitting all these types. So $\M\preceq\N$, and since $\N$ omits $\textbf{q}_\omega(u)$, we have $\e(\omega)=\en(\omega)$, which implies $\M\preceq_\omega^{\rk}\N$.

Let $c:=\mathrm{range}(\textbf{d}^{\N})$. Since $G$ meets $D_b$ for every $b\in M$, we have $M\subseteq\en(c)$. In particular, as $\e(\omega)=\en(\omega)$, $\N\models\omega\subseteq c$. Since $\textbf{d}^{\N}$ is an $\omega$-sequence, ${\N\models|c|=\aleph_0}$. Moreover, $c\notin M$, since otherwise $M\subseteq\en(c)$ implies $\N\models c\in c$, a contradiction. Thus $\M\prec_\omega^{\rk}\N$. Finally, since $\N$ omits $\textbf{q}_i(u)$ for all $i<l_*$ and $\textbf{q}(u)$, we have $\oplus(\N,\Gamma^+)$.
\end{proof}

In particular, suppose $\textbf{a}\in M$, $\M\models |\textbf{a}|>\aleph_0$, and $Y\subseteq\e(\textbf{a})$ is such that $Y\notin\{\e(b):b\in M\}$. By Separation, $Y$ is not parametrically definable in $\M$. Apply Lemma~\ref{rkomega} with $C=Y$, and let $\textbf{a}_*:=c\cap\textbf{a}$ in $\N$. Then $\e(\textbf{a})\subseteq\en(\textbf{a}_*)$, and $\N\models|\textbf{a}_*|=\aleph_0$, since $\textbf{a}_*$ is a subset of $c$ and contains the range of an injection from $\omega$ into $\textbf{a}$ in $\M$. Such an injection exists by $\mathrm{AC}_{\aleph_0}$ in $\M$, and its range gains no members since $\e(\omega)=\en(\omega)$. Moreover,
$$\oplus(\N,\Gamma\cup\{(\textbf{a}_*,Y,\e(\textbf{a})\setminus Y)\})$$
holds. Indeed, any $b\in N$ separating $Y$ and $\e(\textbf{a})\setminus Y$ would yield $b\cap\textbf{a}$ in $\N$ separating $Y$ and $M\setminus Y$, a contradiction.

Assume $\M$ is $\omega$-standard. Let:
. $$\mathcal R(\M)=\{r \in~2^{\omega}: \exists b \in M, \M\models b\subseteq\omega \text{ and }  \forall n<\omega (r(n)=1 \iff \M\models n\in b)        \}$$

\begin{lemma}
\label{badorder}
Let $\M$ be a countable $\omega$-standard model of
$\zf+\mathrm{AC}_{\aleph_0}$. Then there is a countable model $\N$ with
$\M\preceq_{\omega}^{\rk}\N$, together with $t\in\omega^\omega$ and $\beta, e \in N$,
such that
\begin{enumerate}
\item $\beta$ is an ordinal in $\N$,
\item $e:\omega\longrightarrow\beta$ is a bijection in $\N$,

\item For every $n<\omega$,
$ \N\models e(t(n+1))\in e(t(n)).$
\end{enumerate}
Moreover, if $z\in2^\omega$ codes the graph of $t$ by the usual pairing function on $\omega$, then
$z\notin\mathcal R(\N)$.
\end{lemma}
\begin{proof}
Let $\kappa:=(\omega_1)^\M$. Add new constant symbols $c_0,c_1,\ldots$ and let
$$\Gamma:=\D(\M)\cup\{c_{n+1}\in c_n\wedge c_n\in\kappa:n<\omega\}\cup\{\alpha\in c_n:\alpha\in\e(\kappa),\ n<\omega\}.$$
Clearly $\Gamma$ is consistent. We show that the type
$$\textbf{q}_\omega(u):=\{u\in\omega\}\cup\{u\neq b:b\in\e(\omega)\}$$
is non-isolated over $\Gamma$. Otherwise, let $\psi(u,c_0,\ldots,c_l,\bar a)$ isolate it. In particular, \\ ${\Gamma+\exists u\in\omega\,\psi(u,c_0,\ldots,c_l,\bar a)}$ is consistent. So for every $\alpha\in\e(\kappa)$, in $\M$ there are ${\alpha<x_l<\cdots<x_0<\kappa}$ and $b\in\omega$ satisfying $\psi(b,x_0,\ldots,x_l,\bar a)$.

Since $\M\models\mathrm{AC}_{\aleph_0}$, $\kappa$ is regular in $\M$. Therefore, for some $b\in\e(\omega)$, the possible $x_l$'s in the above assertion are unbounded in $\kappa$ in $\M$. It follows that $\Gamma+\psi(b,c_0,\ldots,c_l,\bar a)$ is finitely satisfiable: given finitely many further inequalities on the $c_n$'s, take an old ordinal above the finitely many lower bounds and choose $x_l$ above this ordinal plus the number of further constants. Place those constants in decreasing order between this ordinal and $x_l$. This is a contradiction.

By the Omitting Types Theorem let $\N$ be a countable model of $\Gamma$ omitting $\textbf{q}_\omega(u)$. Then $\M\preceq_\omega^{\rk}\N$. Put $\beta=c_0^\N$. Since $\N\models\beta<\kappa$ and $\beta$ is infinite, take in $\N$ a bijection $e:\omega\longrightarrow\beta$. Define $t\in\omega^\omega$ by $e(t(n))=c_{n+1}^\N$. If the real $z$ coding the graph of $t$ were in $\mathcal R(\N)$, then $\N$ would contain the infinite descending sequence $\langle e(t(n)):n<\omega\rangle$, contradicting Foundation.
\end{proof}

We now introduce the Kumabe-Slaman forcing notion $\mathcal{Q}_{KS}$, see \cite[Appendix A]{kechris} for more details and history on it.
Set
$X=\{h:2^{<\omega}\longrightarrow\{0,1,\bot\}\},$
where the symbol $\bot$ denotes
a blank label.
\begin{dfn}
A condition in $\mathcal{Q}_{KS}$ is a pair $p=(s_p,F_p)$, where for some finite $k_p$,
\begin{enumerate}
\item $s_p:2^{\leq k_p}\longrightarrow\{0,1,\bot\},$

\item $F_p\subseteq2^\omega$ is finite
\end{enumerate}
We say $p\leq q$ when
\begin{itemize}
\item $s_q$ extends $s_p$,

\item $F_q\supseteq F_p$,

\item If $r\in F_p$ and $k_p<n\leq k_q$, then $s_q(r\upharpoonright n)=\bot$.
\end{itemize}
\end{dfn}
Let us  say that $q$ adds no non-blank label
along $r$ beyond $k_p$ if
\[
\forall n\in\omega\,
\bigl(k_p<n\leq k_q
\longrightarrow
s_q(r\upharpoonright n)=\bot\bigr).
\]
The next lemma is proved in \cite[Lemma~72]{kechris}.
\begin{lemma}
\label{topology}
Assume $\M\models\zf$ is $\omega$-standard, $p\in \mathcal{Q}_{KS}^M$, $D\in M$
is dense above $p$ and $F$ is a finite set of reals. Then there is $q\in\operatorname{Ext}_{\M}(D)$ which extends $p$ and
adds no non-blank label along any $r \in F$ beyond $k_p$.
\end{lemma}
\begin{proof}
Let $m=|F|$. Working in $\M$, for every $m$-tuple of reals $\langle t_i:i<m\rangle$, extend $p$ by adding the $t_i$'s to $F_p$ and keeping $s_p$ unchanged. By density, some $q\in D$ extends the resulting condition. Hence $q$ adds no non-blank label along any of the $t_i$'s beyond $k_p$. For $q\in D$ extending $p$, the set of $m$-tuples with this property is clopen in $(2^\omega)^m$, being determined by the restrictions to $k_q$. Thus these clopen sets cover $(2^\omega)^m$ in $\M$. Compactness of $(2^\omega)^m$, which holds in $\zf$, gives a finite subcover in $\M$. As $\M$ is $\omega$-standard, the finite subcover is also a cover in the universe, since this can be checked on finite binary sequences. Apply it to the tuple enumerating $F$.
\end{proof}

Given  $g \in X$ and a  real
$r\in2^\omega$, let $\langle n_k:k<\ell_{g,r}\rangle$ be the strictly increasing enumeration of
$
D_{g,r}:=
\{n<\omega:g(r\upharpoonright n)\neq\bot\}.
$
 and define
$
g[r]:\ell_{g,r}\longrightarrow\{0,1\}
$
by $g[r](k)=g(r\upharpoonright n_k).$

\begin{lemma}
\label{coding}
Suppose $\M\models\zf+\mathrm{AC}_{\aleph_0}$ is countable and
$\omega$-standard, $r\in2^\omega\setminus\mathcal R(\M)$ and $z\in2^\omega$. Assume
$
 \Gamma=\{(a_i,Y_i^1,Y_i^2):i<l_*\},\qquad l_*\leq\omega,
$
and $\oplus(\M, \Gamma)$ holds, where
 $\M\models |a_i|=\aleph_0$.
Then there is a countable
$\N$ with $\M\preceq_{\omega}^{\rk}\N$ such that
$\oplus(\N, \Gamma)$ holds
 and $\N$ contains
$g \in X$ satisfying $g[r]=z$.
\end{lemma}
\begin{proof}
We use the arguments in the proof of Lemma~\ref{rkomega} and in \cite[Appendix A]{kechris}. For $p=(s_p,F_p)\in\mathcal{Q}_{KS}$ and $x\in X$, by $x$ extending $p$ we mean that $s_p\subseteq x$ and
$$\forall t\in F_p\ \forall n>k_p\ (x(t\upharpoonright n)=\bot).$$
Working in $\M$, give $X$ the topology whose basic open sets are the sets of all $x\in X$ extending $p$, for $p\in\mathcal{Q}_{KS}$. Note that these sets are nonempty and clopen, and that two of them have nonempty intersection iff the corresponding conditions have a common extension.

We first make two observations in $\M$. Every basic open set is non-meagre. Indeed, suppose $p\in\mathcal{Q}_{KS}$ and $\langle X_n:n<\omega\rangle$ is a sequence of nowhere dense subsets of $X$. For each $n<\omega$, the set of conditions $q$ extending $p$ such that no $x\in X_n$ extends $q$ is dense above $p$. For all pairs $(n,s)$, where $n<\omega$ and $s$ is a finite labeling for which there is such a $q$ with $s_q=s$, choose simultaneously one such condition. This can be done by $\mathrm{AC}_{\aleph_0}$, since there are only countably many such pairs. For each $n$, the chosen conditions have the property that every condition extending $p$ has a common extension with one of them: if $q'$ extends $q$ and is in the indicated dense set, the chosen condition with finite labeling $s_{q'}$ can be made compatible with $q$ by taking the union of their finite sets of reals. Hence, using a fixed enumeration of the finite labelings, we can recursively choose an increasing sequence of conditions extending $p$, having $k_{p_n}\geq n$, such that no member of $X_n$ extends $p_n$. At each step take the first finite labeling among the chosen conditions for $n$ which permits a common extension, take the longer of the two labelings and the union of their finite sets of reals, and, if necessary, add blank labels to increase $k_{p_n}$. The union of the finite labelings is a member of $X$ extending $p$ and not belonging to $\bigcup_{n<\omega}X_n$.

Next, if $Y\subseteq X$ and the set of members of $Y$ extending $p$ is non-meagre, there is a $q$ extending $p$ such that, for every $q'$ extending $q$, the set of members of $Y$ extending $q'$ is non-meagre. Otherwise the conditions $q$ extending $p$ for which the set of members of $Y$ extending $q$ is meagre form a dense set above $p$. As above, by $\mathrm{AC}_{\aleph_0}$ choose one condition for each finite labeling occurring in this dense set. The union of the basic open sets corresponding to the chosen conditions is dense in the basic open set corresponding to $p$. Its complement in that basic open set is nowhere dense, while its intersection with $Y$ is meagre, as $\mathrm{AC}_{\aleph_0}$ implies that the union of countably many meagre sets is meagre. This contradicts the assumption on $Y$.

We define $\mathcal{Q}$ as in the proof of Lemma~\ref{rkomega}, except that a condition $p$ consists of a condition $(s_p,F_p)\in\mathcal{Q}_{KS}^{\M}$ and a formula $\varphi_p(x,\overline{y_p},\overline{a_p})$, where
$$\M\models\forall x\,\forall\overline{y_p}\ (\varphi_p(x,\overline{y_p},\overline{a_p})\longrightarrow x\in X\text{ and }x\text{ extends }(s_p,F_p)).$$
Put
$$Y_p:=\{d\in X:\M\models\exists\overline{y_p}\ \varphi_p(d,\overline{y_p},\overline{a_p})\},$$
where $X$ is interpreted in $\M$. In place of $(\ast)$ in the proof of Lemma~\ref{rkomega}, require that
\begin{equation*}\tag{$\ast$}
\begin{gathered}
\M\models\text{``For every }(s,F)\in\mathcal{Q}_{KS}\text{ extending }(s_p,F_p),\\
\text{the set of all }d\in Y_p\text{ extending }(s,F)\text{ is non-meagre.''}
\end{gathered}
\end{equation*}
We include $s_p,F_p$ among the parameters $\overline{a_p}$. The order is defined as before, with the additional requirement that $(s_q,F_q)$ extends $(s_p,F_p)$ whenever $p\leq_{\mathcal{Q}}q$. When conjoining a formula with additional parameters, we extend $\overline{a_p}$ accordingly. Clearly, $(\ast)$ is a first-order assertion in $\M$ with parameters $s_p,F_p,\overline{a_p}$. By the first observation, $\mathcal{Q}\neq\emptyset$. Moreover, if $p\in\mathcal{Q}$ and $(s,F)$ extends $(s_p,F_p)$, we can extend $p$ by taking $(s,F)$ as its $\mathcal{Q}_{KS}$-condition and conjoining ``$x$ extends $(s,F)$'' to $\varphi_p$.

We shall use the following consequence of the two observations. Suppose $p\in\mathcal{Q}$ and $Y_p=\bigcup_{n<\omega}X_n$ in $\M$. Then the set of $(s,F)\in\mathcal{Q}_{KS}^{\M}$ extending $(s_p,F_p)$ such that, for some $n<\omega$, the set of members of $X_n$ extending $(s,F)$ satisfies $(\ast)$ with respect to $(s,F)$, is dense above $(s_p,F_p)$ in $\mathcal{Q}_{KS}^{\M}$. Indeed, for any $(s',F')$ extending $(s_p,F_p)$, the set of members of $Y_p$ extending $(s',F')$ is non-meagre. Hence for some $n<\omega$ the set of members of $X_n$ extending $(s',F')$ is non-meagre, and the second observation gives the required extension of $(s',F')$. The same argument applies to a union of finitely many sets. In each application below the sets are defined in $\M$ by a single formula with parameters, so the indicated dense set belongs to $\M$.

Let $\LL:=\LL_{\mathrm{set}}(\M)\cup\{\textbf{d},d_0,d_1,\ldots\}$, and, as in the proof of Lemma~\ref{rkomega}, let
\begin{align*}
\textbf{q}_i(u)&:=\{c\in u:c\in Y_i^1\}\cup\{c\notin u:c\in Y_i^2\},\qquad i<l_*,\\
\textbf{q}_\omega(u)&:=\{u\in\omega\}\cup\{u\neq c:c\in\e(\omega)\}.
\end{align*}
Given an $\LL$-formula $\psi(u)$ and one of the above types, let $D$ be the set of all $p\in\mathcal{Q}$ such that
$$\D(\M)+\varphi_p(\textbf{d},d_0,\ldots,d_{n(p)-1},\overline{a_p})\vdash\neg\exists u\,\psi(u),$$
or for some formula $\theta(u)$ in the type,
$$\D(\M)+\varphi_p(\textbf{d},d_0,\ldots,d_{n(p)-1},\overline{a_p})\vdash\exists u\,(\psi(u)\wedge\neg\theta(u)).$$
We show that for each $p\in\mathcal{Q}$ there is some $q\in D$ extending $p$ such that $(s_q,F_q)$ adds no non-blank label along $r$ beyond $k_p$.

Fix $p\in\mathcal{Q}$. By adding dummy variables and parameters as before, without changing $Y_p$, we may assume that $\psi(u)$ is of the form $\psi(u,\textbf{d},d_0,\ldots,d_{n(p)-1},\overline{a_p})$. Write $\psi(u,x,\overline{y_p},\overline{a_p})$ for the corresponding formula. Apply the above consequence of the two observations to the projections on $x$ of the conjunctions of $\varphi_p$ with $\exists u\,\psi(u,x,\overline{y_p},\overline{a_p})$ and with its negation. By Lemma~\ref{topology}, there is a condition in the resulting dense subset of $\mathcal{Q}_{KS}^{\M}$ which adds no non-blank label along $r$ beyond $k_p$. Taking it as the $\mathcal{Q}_{KS}$-condition and conjoining the corresponding formula and the assertion that $x$ extends that condition, we get an extension of $p$. If the negation was chosen, we are done. So, replacing $p$ by its extension, we may assume that
$$\M\models\forall x\,\forall\overline{y_p}\ (\varphi_p(x,\overline{y_p},\overline{a_p})\longrightarrow\exists u\,\psi(u,x,\overline{y_p},\overline{a_p})).$$

\textit{Claim 1.} There exists some $q\in D$ as required for the type $\textbf{q}_\omega(u)$.

\textit{Proof of Claim 1.} Apply the same argument to the projections on $x$ of
$$\varphi_p\wedge\exists u\,(\psi(u,x,\overline{y_p},\overline{a_p})\wedge u\notin\omega)$$
and of the formulas
$$\varphi_p\wedge\psi(c,x,\overline{y_p},\overline{a_p}),\qquad c\in\e(\omega).$$
These sets have union $Y_p$ and form an $\omega$-sequence (with one additional set) in $\M$. Thus the set of $\mathcal{Q}_{KS}$-conditions which, together with one of the indicated formulas and the assertion that $x$ extends that condition, give a condition in $\mathcal{Q}$ extending $p$, is dense above $(s_p,F_p)$ and belongs to $\M$. By Lemma~\ref{topology} we can choose such a condition adding no non-blank label along $r$ beyond $k_p$. The corresponding extension of $p$ belongs to $D$, as required.

\hfill \textit{\qed End of the proof of Claim 1}\\

\textit{Claim 2.} For every $i<l_*$ there exists some $q\in D$ as required for the type $\textbf{q}_i(u)$.

\textit{Proof of Claim 2.} Toward contradiction, suppose not. For each $c\in\e(a_i)$, consider the formulas
\begin{align*}
&\varphi_p(x,\overline{y_p},\overline{a_p})\wedge\exists u\,(\psi(u,x,\overline{y_p},\overline{a_p})\wedge c\in u),\\
&\varphi_p(x,\overline{y_p},\overline{a_p})\wedge\exists u\,(\psi(u,x,\overline{y_p},\overline{a_p})\wedge c\notin u).
\end{align*}
As the union of their projections on $x$ is $Y_p$, the set of $(s,F)$ extending $(s_p,F_p)$ such that at least one of these formulas, conjoined with ``$x$ extends $(s,F)$'', gives a condition in $\mathcal{Q}$ is dense above $(s_p,F_p)$ and belongs to $\M$.

By Separation in $\M$, let $b\in M$ be such that $c\in\e(b)$ iff $c\in\e(a_i)$ and the following holds in $\M$: for every $t\in 2^\omega$ there exists some $(s,F)$ extending $(s_p,F_p)$, adding no non-blank label along $t$ beyond $k_p$, such that the first of the above formulas, conjoined with ``$x$ extends $(s,F)$'', gives a condition in $\mathcal{Q}$. Note that the latter requirement is expressed by $(\ast)$, so the definition of $b$ does not involve $r$ or $Y_i^1,Y_i^2$.

We show that $Y_i^1\subseteq\e(b)$. Let $c\in Y_i^1$ and $t\in\mathcal R(\M)$. By applying Lemma~\ref{topology} to the above dense set and the finite set $\{r,t\}$, we can choose $(s,F)$ adding no non-blank label along either $r$ or $t$ beyond $k_p$. By our assumption, the second formula cannot give a condition with this $(s,F)$, since otherwise the resulting extension of $p$ belongs to $D$. So the first formula gives a condition, and hence $c\in\e(b)$.

We also show that $Y_i^2\cap\e(b)=\emptyset$. Suppose $c\in Y_i^2\cap\e(b)$. In $\M$, for each $(s,F)$ extending $(s_p,F_p)$ such that the first formula, conjoined with ``$x$ extends $(s,F)$'', gives a condition in $\mathcal{Q}$, consider the clopen set
$$\{t\in2^\omega:\forall n\ (k_p<n\leq k\longrightarrow s(t\upharpoonright n)=\bot)\},$$
where $\mathrm{dom}(s)=2^{\leq k}$. As $c\in\e(b)$, these sets form an open cover of $2^\omega$ in $\M$. By compactness of $2^\omega$ in $\M$, finitely many of them cover $2^\omega$. Since $\M$ is $\omega$-standard, these finitely many clopen sets, considered in the universe, cover $2^\omega$ as well: this can be checked on the finite sequences of length the maximum of the corresponding $k$'s. In particular, $r$ is in one of them. The corresponding $(s,F)$ adds no non-blank label along $r$ beyond $k_p$ and the first formula gives an extension of $p$ in $D$, a contradiction.

Thus $Y_i^1\subseteq\e(b)$ and $Y_i^2\cap\e(b)=\emptyset$, contradicting $\oplus(\M,\Gamma)$. This completes the proof of Claim 2.

\hfill \textit{\qed End of the proof of Claim 2}\\

Now enumerate all the above sets $D$ as $\langle D_n:n<\omega\rangle$. Choose an increasing sequence $\langle p_n:n<\omega\rangle$ of conditions in $\mathcal{Q}$ as follows. Start with $p_0$ for which $k_{p_0}=0$, $s_{p_0}$ assigns $\bot$ to the empty sequence, $F_{p_0}=\emptyset$, and $\varphi_{p_0}$ asserts that $x\in X$ extends $(s_{p_0},F_{p_0})$. Given $p_n$, by Claims 1 and 2 choose $q\in D_n$ extending $p_n$ such that $(s_q,F_q)$ adds no non-blank label along $r$ beyond $k_{p_n}$. Since $F_q$ is a finite set of reals in $\M$ and $r\notin\mathcal R(\M)$, we can choose $k>k_q$ such that $r\upharpoonright k\neq t\upharpoonright k$ for every $t\in F_q$. Extend $s_q$ to $s_{p_{n+1}}$ with domain $2^{\leq k}$ by assigning $z(n)$ to $r\upharpoonright k$ and $\bot$ to all the other new nodes, and put $F_{p_{n+1}}:=F_q$. As $\M$ is $\omega$-standard, this finite labeling belongs to $\M$, and $(s_{p_{n+1}},F_{p_{n+1}})$ extends $(s_q,F_q)$. Conjoin to $\varphi_q$ the assertion that $x$ extends $(s_{p_{n+1}},F_{p_{n+1}})$ to obtain $p_{n+1}\in\mathcal{Q}$, using $(\ast)$. In particular, $p_{n+1}\in D_n$.

Consider the following set of $\LL$-sentences:
$$\D(\M)\cup\{\varphi_{p_n}(\textbf{d},d_0,\ldots,d_{n(p_n)-1},\overline{a_{p_n}}):n<\omega\}.$$
By the definition of $\mathcal{Q}$, it is finitely satisfiable, and hence consistent. By the choice of $\langle p_n:n<\omega\rangle$, all the types $\textbf{q}_\omega(u)$ and $\textbf{q}_i(u)$, $i<l_*$, are non-isolated over this set of sentences, exactly as in the proof of Lemma~\ref{rkomega}: for each formula $\psi(u)$, the set of sentences either implies $\neg\exists u\,\psi(u)$ or implies $\exists u\,(\psi(u)\wedge\neg\theta(u))$ for some formula $\theta(u)$ in the corresponding type. By the Omitting Types Theorem, let $\N$ be a countable model of this set of sentences omitting all these types. So $\M\preceq\N$ and $\e(\omega)=\en(\omega)$, which implies $\M\preceq_\omega^{\rk}\N$, and $\oplus(\N,\Gamma)$ holds. Finally, let $g:=\textbf{d}^{\N}$. Then $g\in X$ and $s_{p_n}\subseteq g$ for every $n<\omega$, identifying the labeling in $\N$ with the actual labeling, since $\N$ is $\omega$-standard. As $k_{p_n}\geq n$ and by our choice of $s_{p_n}$, $g[r]=z$.
\end{proof}
Putting the above results together we get the following:
\begin{lemma}
\label{permanent}
Suppose $\M\models\zf+\mathrm{AC}_{\aleph_0}$ is countable and
$\omega$-standard,
$\beta,e \in M$ are as  in Lemma~\ref{badorder}. Let $z$ be the fixed code from that
lemma, and let $r\in 2^\omega\setminus\mathcal R(\M)$. Apply
Lemma~\ref{coding}, with any $\Gamma$ as in that lemma, to
obtain $\N$ and a labeling $g$ with $g[r]=z$. Then
\[
 \N\preceq_{\omega}^{\rk}\K\subseteq_e\mathcal L\models\zf
 \quad\Longrightarrow\quad r\notin\mathcal R(\mathcal L).
\]
\end{lemma}
\begin{proof}
Suppose $\N\preceq_{\omega}^{\rk}\K\subseteq_e\mathcal L\models\zf$ and, toward a contradiction, suppose $r\in\mathcal R(\mathcal L)$. Let $t\in\omega^\omega$ be the sequence whose graph is coded by $z$, as in Lemma~\ref{badorder}.

By elementarity, $\K$ satisfies that $\beta$ is an ordinal, $e:\omega\longrightarrow\beta$ is a bijection and $g\in X$. Being the least nonzero limit ordinal is absolute for end extensions, so $\omega^{\K}=\omega^{\mathcal L}$. Since $\K$ is $\omega$-standard and $\K\subseteq_e\mathcal L$, the two models have the same natural numbers and finite binary sequences. Moreover, by bounded absoluteness, $\mathcal L$ still satisfies that $\beta$ is an ordinal, $e:\omega\longrightarrow\beta$ is a bijection and $g\in X$, with the same values of $e$ and $g$ as in $\K$.

As $r\in\mathcal R(\mathcal L)$, we can form $D_{g,r}$ and $g[r]$ in $\mathcal L$, identifying the subset of $\omega$ coding $r$ with its characteristic function. Since $\mathcal L$ is $\omega$-standard and $g[r]=z$, this computation in $\mathcal L$ gives a code for $z$. Thus $z\in\mathcal R(\mathcal L)$, and decoding $z$ in $\mathcal L$ gives the sequence $t$. By Lemma~\ref{badorder}, for every $n<\omega$,
$$\mathcal L\models e(t(n+1))\in e(t(n)).$$
Since $\mathcal L$ is $\omega$-standard, $\mathcal L$ satisfies that $\langle e(t(n)):n<\omega\rangle$ is an infinite descending sequence of ordinals, contradicting Foundation in $\mathcal L$.
\end{proof}

\begin{theorem}\label{main}
Assume $\diamondsuit_{\aleph_1}$ holds. Then for every countable
$\omega$-standard model $\M_0$ of $\zf+\mathrm{AC}_{\aleph_0}$ there exists some model $\M$ such that:
\begin{itemize}
\item $\M_0\prec_\omega^{\rk}\M$;
\item $\M$ has cardinality $\aleph_1$;
\item for every $\textbf{a}\in M$, if $\M\models|\textbf{a}|>\aleph_0$,
then $|\mathrm{Ext}_{\M}(\textbf{a})|=\aleph_1$; and
\item if $\M\subseteq_e\N\models\zf$, then $\M=\N$.
\end{itemize}
\end{theorem}

\begin{proof}
First apply Lemma~\ref{badorder} to the given $\M_0$. For the
construction only, write $\M_0$ for this preparatory elementary extension,
and fix its internally countably infinite ordinal $\beta$, its bijection
$e:\omega\longrightarrow\beta$, and the external real $z$ coding a
descending sequence through $\beta$, as in that lemma. The original given
model remains an elementary submodel with the same natural numbers.

Without loss of generality, the universe of this initial model is a
countable ordinal. Fix a $\diamondsuit_{\aleph_1}$-sequence
\[
 \langle(t_\delta,Y_\delta):\delta<\omega_1\rangle
\]
such that $t_\delta\in\omega_1\cup\{\star\}$, $Y_\delta\subseteq\delta$, and,
for every $t\in\omega_1\cup\{\star\}$ and $Y\subseteq\omega_1$, the set
\[
 \{\delta<\omega_1:(t_\delta,Y_\delta)=(t,Y\cap\delta)\}
\]
is stationary. Here $\star$ is not an ordinal.
This is the usual pair-guessing form of diamond: code $(t,Y)$ by a subset
of $\omega_1$ and restrict to the club of ordinals closed under the fixed
coding functions.
Since diamond implies CH, also enumerate all actual binary reals as
\[
 \langle r_\alpha:\alpha<\omega_1\rangle.
\]

By induction on $\alpha<\omega_1$ choose $(\M_\alpha,\Gamma_\alpha)$ so that:
\begin{itemize}
\item[(1)] $\M_\alpha$ is a countable model of $\zf+\mathrm{AC}_{\aleph_0}$, with universe a
countable ordinal $\theta_\alpha$;
\item[(2)] the chain is elementary and preserves $\omega$, and is
continuous at limits;
\item[(3)] $\Gamma_\alpha$ is a countable family of triples
$(a_i,Y_i^1,Y_i^2)$ such that $a_i\in M_\alpha$,
$\M_\alpha\models|a_i|=\aleph_0$, and $\oplus(\M_\alpha,\Gamma_\alpha)$ holds;
\item[(4)] the families $\Gamma_\alpha$ are increasing and continuous.
\end{itemize}
Start with $\Gamma_0=\varnothing$. At a limit take the elementary union
and the union of the families. An old internally countable carrier gains
no members in an elementary extension preserving $\omega$. If a separator
appeared at a limit, its parameter would already occur at an earlier stage,
contradicting (3). Thus (1)--(4) persist at limits.

For a successor stage $\delta+1$, first choose an intermediate model
$\K_\delta$ and an intermediate family $\Gamma'_\delta$ as follows.
The first three cases are used only when $\delta$ is a limit and
$\theta_\delta=\delta$.
\begin{itemize}
\item[(5)] Suppose $t_\delta=\textbf{a}_\delta\in M_\delta$,
$\M_\delta\models|\textbf{a}_\delta|>\aleph_0$,
$Y_\delta\subseteq\mathrm{Ext}_{\M_\delta}(\textbf{a}_\delta)$,
and no $b\in M_\delta$ codes $Y_\delta$.
Apply the consequence of Lemma~\ref{rkomega} to $\M_\delta$, $\textbf{a}_\delta$,
$Y_\delta$, and the pairs in $\Gamma_\delta$. Obtain
$\M_\delta\prec_\omega^{\rk}\K_\delta$ and an internally countably
infinite $a_*$ covering
$\mathrm{Ext}_{\M_\delta}(\textbf{a}_\delta)$, with the required omissions.
Put
\[
 \Gamma'_\delta=\Gamma_\delta\cup
 \{(a_*,Y_\delta,
       \mathrm{Ext}_{\M_\delta}(\textbf{a}_\delta)\setminus Y_\delta)\}.
\]
The added triple satisfies clause (3).

\item[(5$^\star$)] Suppose $t_\delta=\star$ and $Y_\delta\subseteq M_\delta$
is not parametrically definable in $\M_\delta$.
Apply Lemma \ref{auxwhole} with $C=Y_\delta$.
Obtain $\M_\delta\prec_\omega^{\rk}\K_\delta$ and an internally countably
infinite $c_\delta$ with
\[
 M_\delta\subseteq\mathrm{Ext}_{\K_\delta}(c_\delta),
\]
preserving $\Gamma_\delta$, such that no definable class in $\K_\delta$
has trace $Y_\delta$ on $M_\delta$. Indeed, by Separation on $c_\delta$, such a class would give a set separating $Y_\delta$ from $M_\delta\setminus Y_\delta$. Put
\[
 \Gamma'_\delta=\Gamma_\delta\cup
       \{(c_\delta,Y_\delta,M_\delta\setminus Y_\delta)\}.
\]
The added triple therefore satisfies (3).

\item[(6)] Suppose $t_\delta=\textbf{a}_\delta\in M_\delta$,
$Y_\delta=\varnothing$, and
$\rk_\omega^{\M_\delta}(\textbf{a}_\delta)=\infty$.
Apply the preservation clause of Lemma~\ref{rk}, with
$\textbf{a}=\omega$ and $\textbf{b}=\textbf{a}_\delta$, to obtain
$\M_\delta\prec_\omega^{\rk}\K_\delta$ preserving $\Gamma_\delta$, and
\[
 \mathrm{Ext}_{\K_\delta}(\textbf{a}_\delta)
       \ne\mathrm{Ext}_{\M_\delta}(\textbf{a}_\delta).
\]
Put $\Gamma'_\delta=\Gamma_\delta$. There is no conflict with (5), since
the empty set is coded in $\M_\delta$.

\item[(7)] In all other cases use the same preservation clause of
Lemma~\ref{rk}, now with $\textbf{a}=\omega$ and
$\textbf{b}=(\omega_1)^{\M_\delta}$. Part (3) of Lemma~\ref{rklem}
applies, so it gives a proper extension preserving $\Gamma_\delta$.
Put $\Gamma'_\delta=\Gamma_\delta$.
\end{itemize}
Case (7) makes the chain proper even at otherwise idle stages.

After the applicable case, perform one more step:
\begin{itemize}
\item[(8)] If $r_\delta\in\mathcal R(\K_\delta)$, put
$\M_{\delta+1}=\K_\delta$. Otherwise apply Lemma~\ref{coding} to
$\K_\delta$, the real $r_\delta$, the fixed real $z$, and all pairs in
$\Gamma'_\delta$. Let $\M_{\delta+1}$ be the resulting model, containing
a labeling $g_\delta$ with $g_\delta[r_\delta]=z$.
In either case put $\Gamma_{\delta+1}=\Gamma'_\delta$.
\end{itemize}
All previously imposed omissions are preserved at this step.
Lemma~\ref{permanent} ensures that a real treated by the second
alternative remains excluded from every $\zf$ end extension of every
later elementary extension preserving $\omega$.

Relabel each proper successor extension by a larger countable ordinal,
fixing every old element, and take unions at limits. Thus
$\langle\theta_\alpha:\alpha<\omega_1\rangle$ is strictly increasing and
continuous. In particular,
\[
 C_0=\{\delta<\omega_1:\delta\text{ is a limit and }\theta_\delta=\delta\}
\]
is club. We apply diamond on this club of fixed points.

Finally put $\M=\bigcup_{\alpha<\omega_1}\M_\alpha$.
It is an $\omega$-standard elementary extension of the original given
model. Every successor stage is proper, so $|M|=\aleph_1$.

For the third clause, fix $\textbf{a}\in M$ with
$\M\models|\textbf{a}|>\aleph_0$. The guessing set for
$(t,Y)=(\textbf{a},\varnothing)$ is stationary.
Intersect it with $C_0$ and a tail on which $\textbf{a}\in M_\delta$.
By Lemma~\ref{rklem}(3), clause (6) applies at each of the resulting
$\aleph_1$ many stages and adds a new member of $\textbf{a}$.
These new members are distinct, because each is outside the entire
earlier stage. Therefore
\[
 |\mathrm{Ext}_{\M}(\textbf{a})|=\aleph_1.
\]
It remains to prove the last clause. Suppose $\M\subseteq_e\N\models\zf$. We make the following claims.

\textit{Claim 1.} $\mathcal R(\N)=\mathcal R(\M)$.

\textit{Proof of Claim 1.} If
$r\in\mathcal R(\N)\setminus\mathcal R(\M)$, choose $\delta$ with
$r=r_\delta$. Then $r\notin\mathcal R(\K_\delta)$, and clause (8) supplied
$g_\delta[r]=z$. Lemma~\ref{permanent}, applied through the final
elementary union, contradicts $r\in\mathcal R(\N)$. Consequently,
\begin{equation}\label{reals}
 \mathcal R(\N)=\mathcal R(\M).
\end{equation}
\hfill \textit{\qed End of the proof of Claim 1}\\

\textit{Claim 2.} For every external $C\subseteq M$,
\begin{equation}\label{class}
 \begin{gathered}
 \text{if }C\cap\mathrm{Ext}_{\M}(a)\text{ is coded in }\M
 \text{ for every internally countable }a\in M,\\
 \text{then }C\text{ is parametrically definable in }\M.
 \end{gathered}
\end{equation}
\textit{Proof of Claim 2.} Suppose otherwise. By the usual club argument, there is a club
$C_1\subseteq C_0$ such that
\[
 (\M_\delta,C\cap M_\delta)\preceq(\M,C)\qquad(\delta\in C_1).
\]
For completeness, choose external Skolem functions for the countable
language with the predicate $C$ and close the stage domains under these
functions. At every such stage, $C\cap M_\delta$ is undefinable:
for each $\LL_{\mathrm{set}}$-formula $\varphi(u,\bar v)$, the assertion
\[
 \forall\bar v\,\exists u\,
       \neg\bigl(C(u)\leftrightarrow\varphi(u,\bar v)\bigr)
\]
holds in $(\M,C)$ and hence in its indicated elementary substructure.

Choose $\delta\in C_1$ at which diamond guesses
$(t_\delta,Y_\delta)=(\star,C\cap\delta)$.
Clause (5$^\star$) adds a countable carrier $c_\delta$ and the triple
\[
 (c_\delta,C\cap M_\delta,M_\delta\setminus C)
\]
to $\Gamma_{\delta+1}$. By (3) and (4), no $b\in M$ separates these two sets.
But a set in $\M$ coding
$C\cap\mathrm{Ext}_{\M}(c_\delta)$ would separate it, since
$c_\delta$ covers $M_\delta$. This contradiction proves
\eqref{class}.

\hfill \textit{\qed End of the proof of Claim 2}\\

We now show that $\N$ is conservative over $\M$. Let $C$ be the trace on $M$ of a class definable in $\N$, say
\[
 C=\{u\in M:\N\models\psi(u,p)\},\qquad p\in N.
\]
Let $a\in M$ be internally countable and nonempty, and choose in $\M$
a surjection $f:\omega\longrightarrow a$. By Separation in $\N$ form
\[
 r=\{n\in\omega:\N\models\psi(f(n),p)\}.
\]
The end extension preserves the old $\omega$, $a$, and the values of $f$.
By \eqref{reals}, $r$ is represented in $\M$. Thus in $\M$ we may
form the image $b=f[r]$, and
\[
 \mathrm{Ext}_{\M}(b)=C\cap\mathrm{Ext}_{\M}(a).
\]
The empty case is immediate. Equation~\eqref{class}
therefore makes $C$ definable in $\M$. Since the definition in $\N$ and
its parameters were arbitrary, $\N$ is conservative over $\M$.
Lemma~\ref{en} now gives $\N=\M$.
\end{proof}

{\bf AI Declaration.} Most of this paper was written before the advent of generative AI, at which time a weaker result was obtained: assuming $\diamondsuit_{\aleph_1}$ and given the initial countable model, there exists an $\omega$-standard model of $\mathrm{ZF}$ of cardinality $\aleph_1$ such that every proper end extension of it to a model of $\zf$ contains a new real. The use of Kumabe–Slaman forcing was suggested by ChatGPT-6.2 Sol, which led to the strengthening of this result to Theorem~\ref{main}.
AI was also used to assist with exposition and proof reviews.

\end{document}